\documentclass[12pt,reqno]{article}
\usepackage{amssymb}
\usepackage{amsmath}
 \usepackage{mathrsfs}
\usepackage{amsfonts}
\usepackage{xcolor}
\usepackage[colorlinks,linkcolor=red,anchorcolor=green,citecolor=blue]{hyperref}
\DeclareRobustCommand{\rev}[1]{\textcolor{blue}{\hypersetup{linkcolor=blue}#1}}
\usepackage{graphicx,cite,enumerate,tikz,amsthm,amscd,bm,amssymb,changepage,mathrsfs}
\usepackage{indentfirst}
\usepackage[title]{appendix}
\newtheorem{proposition}{Proposition}[section]
\newtheorem{lemma}[proposition]{Lemma}
\newtheorem{ass}[proposition]{Assumption}
\newtheorem{theorem}[proposition]{Theorem}
\newtheorem{corollary}[proposition]{Corollary}
\newtheorem{remark}[proposition]{Remark}
\newtheorem{definition}[proposition]{Definition}

\renewcommand{\theequation}{\thesection.\arabic{equation}}
\renewcommand{\oddsidemargin}{5mm}

\renewcommand\appendix{\par
    \setcounter{section}{0}
    \setcounter{subsection}{0}
    \gdef\thesection{{Appendix} \Alph{section}}}
\allowdisplaybreaks[4]

\begin{document}
\parindent 15pt
\renewcommand{\theequation}{\thesection.\arabic{equation}}
\renewcommand{\baselinestretch}{1.15}
\renewcommand{\arraystretch}{1.1}
\renewcommand{\vec}[1]{\bm{#1}}
\title{Mean-Field Limit and Long Time Stability of Stochastic Stein Interacting Particle Systems on Digraph Measures
\thanks{This work is supported by National Natural Science Foundation of China (No.12371243).}}
\author{Haihan Yang,$^{a,}$\thanks{Email: haihanyang@njust.edu.cn}~~~Xueru Liu$^{b,}$\thanks{Email: dg21210009@smail.nju.edu.cn
}~~~Yan Lv,$^{a,}$\thanks{Corresponding author. Email:
lvyan@njust.edu.cn}~~~Wei Wang$^{c,}$\thanks{ Email: wangweinju@nju.edu.cn}\vspace{6pt}\\
	{ \footnotesize $^a$ School of Mathematics and Statistics, Nanjing University of Science and Technology,}\\ {\footnotesize Nanjing, 210094, P. R. China.}\\	
{ \footnotesize $^b$  School of Mathematical Sciences, Dalian University of Technology,}\\ {\footnotesize Dalian, 116024, P. R. China.}\\	
{\footnotesize $^c$ School of Mathematics, Nanjing University, Nanjing, 210023, P. R. China.}}

\date{}
\maketitle
\begin{abstract}
We study stochastic Stein interacting particle systems on digraph measures associated with large network structures. Under uniform convexity and regularity conditions on the confining potential, we establish global well-posedness of the heterogeneous McKean--Vlasov dynamics. We prove exponential convergence of the limiting system to the Gibbs equilibrium when the interaction strength is sufficiently small relative to the squared noise intensity. To handle the long time behavior of empirical measures, we develop a weighted bounded Lipschitz framework and obtain a uniform-in-time mean-field approximation estimate under a sufficient coupling threshold that is uniform in the particle number. Combining these results, we derive a long time stability estimate for the particle system, with an error decomposition accounting for particle coupling and sampling, label discretization, and digraph measure approximation.
  \textbf{MSC(2020) subject classifications:} 35Q62, 60J60, 05C80, 60K35.
\end{abstract}

\section{Introduction}
Interacting particle systems provide a natural framework for describing the collective dynamics of large populations, with applications ranging from statistical physics and collective behavior to networked systems \cite{Battiston2026,Spohn2012}. In many applications, the interaction between particles is mediated by an underlying interaction network, where vertices represent individual agents and edges encode the influence exerted between them. A typical network based stochastic particle system takes the form
\[dX_i(t)=\frac{1}{N}\sum_{j=1}^NA_{ij}^Nb(X_i(t),X_j(t))\,dt+\sigma\,dB_i(t),\qquad i=1,\ldots,N,\]
where \(A_{ij}^N\) describes the influence of particle \(j\) on particle \(i\). In the large-scale limit ($N \to \infty$), such discrete systems are naturally connected to mean-field descriptions, in which the discrete interaction topology is replaced by an appropriate continuum limit. While classical mean-field models typically assume symmetric or reciprocal interactions (e.g., $A_{ij}^N = A_{ji}^N$), realistic interactions in large-scale networked systems \cite{Helbing2001, Jabin2025} are intrinsically directed, asymmetric, and heterogeneous.\par

A particularly important application of interacting particle systems arises in particle-based sampling, where the goal is to approximate a target probability distribution, typically of Gibbs type
\[\rho_{\infty}(x)=\frac{1}{Z}e^{-V(x)},\qquad Z=\int_{\mathbb{R}^{d}}e^{-V(x)}\,dx,\]
where the partition function $Z$ is typically intractable or computationally prohibitive to evaluate. Such challenges arise ubiquitously in Bayesian inference \cite{Stuart2010} and machine learning \cite{Zhuo2018}, where $V$ represents a negative log-posterior potential. One powerful deterministic approach to this problem is Stein Variational Gradient Descent (SVGD)\cite{Liu2016}, which recasts posterior sampling as a variational optimization problem over the space of probability measures. To recall the variational formulation, let $\mu\in\mathscr{P}(\mathbb{R}^d)$ denote a probability measure with a smooth density and finite relative entropy with respect to $\rho_\infty$ and consider the perturbation induced by the transport map
\[T_{\varepsilon,\phi}(x)=x+\varepsilon\phi(x),\]
where $\varepsilon>0$ is small and $\phi$ is a sufficiently regular vector field. The basic principle of SVGD is to choose $\phi$ so that the push-forward $T_{\varepsilon,\phi\#}\mu$ approaches the target distribution $\rho_{\infty}$ as rapidly as possible in terms of the Kullback--Leibler divergence. More precisely, one considers the instantaneous optimization problem
\[\sup_{\phi\in\mathcal H,\ \|\phi\|_{\mathcal H}\leq1}\left\{-\left.\frac{d}{d\varepsilon}
\operatorname{KL}\bigl(T_{\varepsilon,\phi\#}\mu\,\Vert\,\rho_{\infty}\bigr)\right|_{\varepsilon=0}\right\},\]
where $\mathcal H$ is a suitable Hilbert space of vector fields. The first variation is given by
\[-\left.\frac{d}{d\varepsilon}\operatorname{KL}\bigl(T_{\varepsilon,\phi\#}\mu\,\Vert\,
\rho_{\infty}\bigr)\right|_{\varepsilon=0}=\int_{\mathbb{R}^{d}}\bigl(\nabla\log\rho_{\infty}(x)\cdot\phi(x)
+\nabla\cdot\phi(x)\bigr)\,\mu(dx).\]
Since $\nabla\log\rho_{\infty}=-\nabla V$, this variational derivative does not involve the unknown normalization constant $Z$. If $\mathcal H$ is chosen to be a reproducing kernel Hilbert space associated with a sufficiently regular positive definite kernel $K$, the corresponding steepest descent direction takes the form
\[\phi_{\mu}^{*}(x)=-\int_{\mathbb{R}^{d}}\Bigl(\nabla K(x-y)+K(x-y)\nabla V(y)\Bigr)\,\mu(dy).\]
Thus, the variational formulation naturally induces the Stein interaction kernel
\[b(x,y)=\nabla K(x-y)+K(x-y)\nabla V(y).\]
Replacing $\mu$ with the empirical measure $\mu^{N}=\frac{1}{N}\sum_{j=1}^{N}\delta_{X_j}$
then yields the classical Stein interacting particle system, whose mean-field limit and long time behavior have been studied in the literature. However, classical SVGD is deterministic and typically relies on homogeneous reciprocal interactions, which motivates the incorporation of stochastic diffusion and more general network interaction structures.\par

Motivated by distributed sampling and optimization over networked systems, we consider a stochastic Stein interaction particle system in which each particle combines Langevin diffusion with information exchanged through a communication network. Let $X_i(t)\in\mathbb R^d$, $i=1,\ldots,N$, denote the position of the $i$-th particle.
The dynamics are governed by the stochastic Stein interaction particle systems
\begin{align}\label{sec1-eq1.1}
dX_i(t)=-\frac{\kappa}{N}\sum_{j=1}^{N}A_{ij}^{N}&\Big(\nabla K(X_i(t)-X_j(t))+K(X_i(t)-X_j(t))\nabla V(X_j(t))\Big)dt\notag\\
&-\frac{\sigma^2}{2}\nabla V(X_i(t))dt
+\sigma\,dB_i(t).
\end{align}
Here $X_i(0)=X_i^0$, the $\{B_i\}_{i=1}^N$ are independent standard $d$-dimensional Brownian motions, and $A^N=(A_{ij}^N)_{i,j=1}^N$ is the adjacency matrix. The parameter $\kappa>0$ controls the strength of the network interaction, and the noise parameter $\sigma>0$ controls both the Brownian forcing and the confining Langevin drift. The balance between $\sigma$ and $\kappa$ plays an important role in
our stability estimates; see Theorems~\ref{thm:digraph_stability} and~\ref{thm:sec5-uniform-chaos}.  In contrast to the reciprocal all-to-all interactions in classical mean-field systems, the coefficients $A_{ij}^{N}$ are not required to be symmetric, allowing the interaction between particles to be directed and heterogeneous. To describe the large-scale limit of such networked particle systems, various graph limit frameworks have been developed. For dense networks, graphons \cite{Lovasz2006} provide a natural representation of the limiting interaction structure. More general frameworks have been introduced to accommodate broader classes of network structures. In this work, we adopt the digraph measures (DGMs) framework \cite{Kuehn2022}, which represents the limiting incoming interaction structure by fiber measures on the label space. \par

Since one works with DGMs, this measure also depends on an additional variable $u\in Q$, representing the heterogeneity of the graph, where $Q$ denotes the set of all possible values of the graph variable. As $N\to \infty$, any two given particles become increasingly uncorrelated. A given particle $X_i$ behaves similarly to $\bar{X}_u$ for $u \in Q$, which solves
\begin{align}\label{sec1-eq1.2}
\bar X_u(t)=&\bar X_u(0)-\kappa\int_0^t\Bigg(\int_Q\int_{\mathbb R^d}\Big(\nabla K(\bar X_u(s)-y)+K(\bar X_u(s)-y)\nabla V(y)\Big)\bar\mu_{v,s}(dy)\,\eta_u(dv)\Bigg)ds \notag\\
&-\frac{\sigma^2}{2}\int_0^t \nabla V(\bar X_u(s))\,ds
+\sigma\,B_u(t),
\end{align}
where $\bar{\mu}_{u,t}=\mathscr{L}(\bar X_u(t))$, for $u\in Q$. $\eta_u$ is the fiber measure associated with the limiting graph topology induced by $A_{ij}^N$ (see \cite{Kuehn2022}). The dynamics of \eqref{sec1-eq1.2} naturally corresponds to a weak solution of the coupled semilinear Vlasov--Fokker--Planck system
\begin{align}\label{sec1-eq1.03}
\partial_t\bar\mu_t=&\,\frac{\sigma^2}{2}\Delta_x\bar\mu_t
+\frac{\sigma^2}{2}\nabla_x\cdot\left(\int_Q\bar\mu_{u,t}\nabla_xV\,du\right)\notag\\
&+\kappa\,\nabla_x\cdot\left(\int_Q\bar\mu_{u,t}\int_QK*\big(\nabla_x\bar\mu_{v,t}
+\bar\mu_{v,t}\nabla_xV\big)\eta_u(dv)\,du\right).
\end{align}
with averaged initial measure $\bar\mu_0:=\int_Q\bar\mu_{u,0}\,du$, where $\bar{\mu}_{t}:=\int_{Q}\bar{\mu}_{u,t}\,du$ denotes the macroscopic law at time $t$. Recent work has addressed long time particle approximations for Stein variational dynamics. Balasubramanian, Banerjee, and Korba \rev{\cite{BalasubramanianBanerjeeKorba2026}} obtain uniform in averaging time estimates in distributional metrics and uniform in time estimates in selected Stein-feature metrics for deterministic SVGD. Banerjee and Kim \cite{BanerjeeKim2026} use entropy dissipation to establish quantitative target convergence and uniform-in-time propagation of chaos for Langevin-regularized SVGD with homogeneous all-to-all interactions, without requiring small interaction strength. However, positivity of the spatial kernel alone does not guarantee a nonnegative interaction contribution to entropy dissipation on directed heterogeneous networks. Our stability analysis therefore accounts explicitly for the network structure.

Working toward two primary goals, we first establish the global well-posedness of the heterogeneous McKean--Vlasov characteristic flow (Theorems \ref{sec3-thm-wellposedness} \& \ref{sec3-thm-weak-solution}), and under a suitable small coupling condition, establish its long time stability through macroscopic relative entropy decay (Theorem \ref{thm:digraph_stability}), limiting contractivity (Theorem \ref{thm:sec5-macro-contractivity}), and uniform-in-time particle propagation of chaos (Theorem \ref{thm:sec5-uniform-chaos}). Unlike classical literature requiring uniform Lipschitz continuity or global boundedness on the coefficients \cite{Kuehn}, our interaction drift involves nonlinear couplings between the kernel $K$ and the confining gradient $\nabla V$. We overcome this by developing a decoupled fixed-point construction at the level of deterministic measure paths, combined with synchronous stochastic characteristics and weighted moment estimates. This yields existence and uniqueness of the mean-field characteristic flow without assuming global Lipschitz continuity of $\nabla V$, under the dissipativity and growth conditions in Assumption~\ref{ass:basic}. In contrast to existing deterministic or kernel based gradient flow frameworks \cite{Carrillo2025, Lu2019} that require factorizing assumptions (e.g., $K = K_{1/2} * K_{1/2}$), our approach directly accommodates general positive definite kernels $K \in C^4 \cap W^{2,\infty}$ without imposing structural decomposition constraints. Previous literature \cite{Kuehn2026} predominantly focuses on periodic domains (the torus $\mathbb{T}^d$) where the spatial domain is compact and boundary effects vanish. In contrast, we tackle the full non-compact Euclidean space $\mathbb{R}^d$ with an unbounded confining potential $V(x) \to +\infty$, addressing the growth of $\nabla V$ via weighted Lyapunov moment estimates. To obtain a stability theory that remains meaningful at the particle level, we introduce a weighted bounded Lipschitz distance and combine a backward Kolmogorov duality argument with uniform Lyapunov estimates to derive exponential contractivity of the limiting dynamics. We prove a uniform-in-time propagation of chaos estimate for the stochastic particle system, in whichthe error accounts for the particle number and the approximation of the digraph measures. The balance between noise and interaction is governed by $\kappa/\sigma^2$. Indeed, in the rescaled time $\tau=\sigma^2t$, Brownian scaling gives unit noise and a confining coefficient of $1/2$, while the interaction coefficient becomes $\kappa/\sigma^2$. Thus increasing $\sigma$ at fixed $\kappa$ improves the balance underlying the stability estimates, whereas increasing $\kappa$ at fixed $\sigma$ reduces the dissipation margins (Theorems~\ref{thm:digraph_stability}, \ref{thm:sec5-macro-contractivity}). Finally, combining the macroscopic exponential stability with the uniform-in-time mean-field estimate yields a long time stability bound for the empirical measure, showing that for fixed $N$ the particle system remains within an explicitly controlled neighborhood of the Gibbs equilibrium.\par

The remainder of this paper is organized as follows. In Section \ref{sec2}, we introduce the functional framework, the digraph measure formulation, and the standing assumptions. Section \ref{sec3} is devoted to the well-posedness of the mean-field characteristic flow and the associated McKean--Vlasov equation. In Section \ref{sec4}, we investigate the long-time behavior of the heterogeneous digraph McKean--Vlasov equation and the stochastic particle system, including entropy decay, exponential stability, and uniform-in-time propagation of chaos. The proofs of the main results are collected in Section \ref{sec5}.
\section{Preliminaries and standing assumptions}\label{sec2}
In this section, we introduce the functional framework for the heterogeneous McKean--Vlasov dynamics. Let ($\Omega,\mathscr{F},\{\mathscr{F}_t\}_{t\geqslant0},\mathbb{P}$) be a filtered probability space with a filtration $\{\mathscr{F}_t\}_{t\geq0}$, we take $Q=[0,1]$ as the label space, endowed with the Euclidean distance and the Lebesgue measure.
\subsection{Probability measures and weighted bounded Lipschitz distance}
Let $d\in\mathbb N$. Write $\mathscr P(\mathbb R^d)$ for the Borel probability measures on $\mathbb R^d$ and $\mathcal M(\mathbb R^d)$ for the finite signed Borel measures. For the confining potential $V:\mathbb R^d\to[0,\infty)$, define the $V$-moment of $\mu\in\mathscr P(\mathbb R^d)$ and the class of probability measures with finite $V$-moment by
\[
M_V(\mu):=\int_{\mathbb R^d}(1+V(x))\,\mu(dx),\qquad
\mathscr P_V(\mathbb R^d):=\{\mu\in\mathscr P(\mathbb R^d):M_V(\mu)<\infty\}.
\]
For label indexed probability measures, we use the space of pointwise defined measurable families
\[\mathscr P_V(Q):=
\Big\{\boldsymbol\mu=(\mu_u)_{u\in Q}:
\begin{array}{l}
u\mapsto\mu_u\in\mathscr P_V(\mathbb R^d)~\text{is Borel measurable with respect}\ \\[1mm]
\displaystyle \text{ to the weak topology,} ~~\sup_{u\in Q}M_V(\mu_u)<\infty
\end{array}
\Big\}.
\]

For $p\geq1$, we also write
\[\mathscr P_p(\mathbb R^d):=\left\{\mu\in\mathscr P(\mathbb R^d):m_p(\mu):=\int_{\mathbb R^d}|x|^p\,\mu(dx)<\infty\right\}.\]
The $p$-Wasserstein distance between $\mu,\nu\in\mathscr{P}_p(\mathbb{R}^d)$ is defined by
\[W_p(\mu,\nu):=\left(\inf_{\pi\in\Pi(\mu,\nu)}\int_{\mathbb R^d\times\mathbb R^d}|x-y|^p\,\pi(dx,dy)\right)^{1/p},\]
where $\Pi(\mu,\nu)$ denotes the set of all couplings of $\mu$ and $\nu$.

We denote by $BL(\mathbb R^d)$ the space of bounded Lipschitz functions equipped with the norm
\[\|f\|_{BL}:=\|f\|_{L^\infty(\mathbb R^d)}+\operatorname{Lip}_f,\]
where
\[\operatorname{Lip}_f:=\sup_{x\neq y}\frac{|f(x)-f(y)|}{|x-y|}.\]
Motivated by the unbounded confinement potential, we introduce the
weighted bounded Lipschitz space
\[BL_V(\mathbb R^d):=\left\{\varphi\in C(\mathbb R^d):\|\varphi\|_{BL_V}<\infty\right\},\]
where
\[\|\varphi\|_{BL_V}:=\sup_{x\in\mathbb R^d}\frac{|\varphi(x)|}{1+V(x)}+\sup_{x\neq y}
\frac{|\varphi(x)-\varphi(y)|}{|x-y|\bigl(1+V(x)+V(y)\bigr)}.\]
We further define the space of finite signed measures with finite
$V$-moment by
\[\mathcal M_V(\mathbb R^d):=\left\{\sigma\in\mathcal M(\mathbb R^d):\int_{\mathbb R^d}(1+V(x))\,d|\sigma|(x)<\infty\right\}.\]
For $\sigma\in\mathcal M_V(\mathbb R^d)$, its weighted bounded
Lipschitz dual norm is defined by
\[\|\sigma\|_{BL_V^*}:=\sup_{\|\varphi\|_{BL_V}\leq1}\left|\int_{\mathbb R^d}\varphi(x)\,\sigma(dx)\right|.\]
In particular, for $\mu,\nu\in\mathscr P_V(\mathbb R^d)$, we use
\[\|\mu-\nu\|_{BL_V^*}=\sup_{\|\varphi\|_{BL_V}\leq1}\left|\int_{\mathbb R^d}\varphi(x)\,(\mu-\nu)(dx)\right|\]
as the weighted bounded Lipschitz distance between $\mu$ and $\nu$. By the definition of $\|\cdot\|_{BL_V}$, we have
\[|\varphi(x)|\leq(1+V(x))\|\varphi\|_{BL_V},\qquad x\in\mathbb R^d.\]
Consequently,
\[\|\sigma\|_{BL_V^*}\leq\int_{\mathbb R^d}(1+V(x))\,d|\sigma|(x),\qquad\sigma\in\mathcal M_V(\mathbb R^d).\]
In particular, $\|\mu-\nu\|_{BL_V^*}$ is finite for all
$\mu,\nu\in\mathscr P_V(\mathbb R^d)$ and is well defined for
empirical probability measures.
For two probability measures $\mu$ and $\nu$ admitting densities,
we define the total variation norm by
\[\|\mu-\nu\|_{TV}:=\int_{\mathbb R^d}|\mu(x)-\nu(x)|\,dx.\]
\subsection{Relative entropy, Fisher information and Digraph measures}
Following the heuristic argument in \cite{qliu}, the classical Stein dynamics can be interpreted formally as a gradient flow of the Kullback--Leibler divergence (relative entropy)
\[
\mu \longmapsto \mathrm{KL}(\mu\|\mu_\infty)
:= \int_{\mathbb R^d}\mu(x)\log\frac{\mu(x)}{\mu_\infty(x)}\,dx,
\]
with respect to a generalized optimal transport metric induced by the reproducing kernel Hilbert space associated with \(K\). To describe the corresponding entropy dissipation, we introduce the relative Fisher information of \(\mu\) with respect to \(\mu_\infty\), defined by
\[
\mathcal I(\mu\|\mu_\infty)
:=\int_{\mathbb R^d}
\left|
\nabla_x\log\left(\frac{\mu(x)}{\mu_\infty(x)}\right)
\right|^2\mu(x)\,dx.
\]
If the reference probability distribution $\mu_\infty \propto e^{-V}$ satisfies a logarithmic Sobolev inequality (LSI) with a constant $\lambda_{LSI} > 0$, then, for any absolutely continuous probability measure $\mu \in \mathscr{P}_{\text{ac}}(\mathbb{R}^d)$ such that $\mathcal{I}(\mu\|\mu_\infty) < \infty$, the relative entropy is bounded from above (see, \cite[Eq. (9.27)]{Villani})
\begin{align}\label{logsobolev}
\mathrm{KL}(\mu\|\mu_\infty) \leq \frac{1}{2\lambda_{LSI}} \mathcal{I}(\mu\|\mu_\infty),
\end{align}
where we utilized the identity $\nabla_x \log \mu_\infty(x) = -\nabla V(x)$.

Let $\mathcal M_+(Q)$ denote the space of finite positive Borel measures on $Q$. We denote by $\mathcal B(Q,\mathcal M_+(Q))$ the space of bounded measurable maps from $Q$ into $\mathcal M_+(Q)$, and by
$C(Q,\mathcal M_+(Q))$ the space of continuous maps from $Q$ into $\mathcal M_+(Q)$.
In our paper, let $Q_1,Q_2\subseteq\mathbb{R}^{d}$. The reference measure of the product space $Q_1\times Q_2$ is $\mu_{Q_1}\otimes\mu_{Q_2}$ via Carath\'{e}odory's extension. The finite positive measures $\eta\in\mathcal{M}_+(Q_1\times Q_2)$ considered in this paper have the following form \cite[Chapter 1]{Bogachev}
$$\int\limits_{Q_1\times Q_2}fd\eta=\int\limits_{Q_1}\int\limits_{Q_2}f(x,y)\eta_x(\mathrm{d}y)d\mu_{Q_1}(x),\quad\forall f\in\mathcal{C}_{b}(Q_1\times Q_2),$$
where $\eta_x$ is called the fiber measure.
\begin{definition}
 \cite{Kuehn}
 (i) Let $BL(\mathbb{R}^d)$ denote the space of bounded Lipschitz continuous functions, and define $$BL_1\left(\mathbb{R}^d\right):=\{f\in BL\left(\mathbb{R}^d\right):BL(f):=\|f\|_\infty+\operatorname{Lip}_f\leq1\}.$$
 (ii)  For $\eta_x, \nu_x\in \mathcal{M}_+(\mathbb{R}^{d})$, the bounded Lipschitz distance is defined as
$$d_{BL}(\eta_x,\nu_x):=\sup\limits_{f\in BL_1(\mathbb{R}^d)}\int_{\mathbb{R}^d}f(y)\:\left(\eta_x(\mathrm{d}y)-\nu_x(\mathrm{d}y)\right).$$
(iii) For $\eta, \nu \in \mathcal{B}(\mathbb{R}^{d}, \mathcal{M}_+(\mathbb{R}^{d}))$ corresponding to the  fiber measure $\eta_x, \nu_x \in \mathcal{M}_+(\mathbb{R}^{d})$, the uniform bounded Lipschitz metric is defined as
$$d_\infty(\eta,\nu):=\sup_{x\in\mathbb{R}^d}d_{BL}(\eta_x,\nu_x).$$
(iv) For $\eta \in \mathcal{B}(\mathbb{R}^{d}, \mathcal{M}_+(\mathbb{R}^{d}))$  corresponding to the fiber measure $\eta_x \in \mathcal{M}_+(\mathbb{R}^{d})$, the bounded Lipschitz norm is defined as
$$\|\eta\|:=\sup\limits_{x\in \mathbb{R}^d}\sup\limits_{f\in BL_1(\mathbb{R}^d)}\int\limits_{\mathbb{R}^d}f(y)\:\eta_x(\mathrm{d}y).$$
\end{definition}
\begin{definition}[Discrete digraph measures]\label{def:discrete-digraph-measures}
For $N\ge1$, let
\[
Q_1^N:=\left[0,\frac1N\right],\qquad
Q_i^N:=\left(\frac{i-1}{N},\frac{i}{N}\right],\quad i=2,\ldots,N,
\]
so that $\{Q_i^N\}_{i=1}^N$ forms a partition of $Q=[0,1]$. For a nonnegative matrix $A^N=(A_{ij}^N)_{i,j=1}^N$, define the associated discrete digraph measures by
\[
\eta_{u,N}^{A^N}(dv):=\sum_{i=1}^N I_{Q_i^N}(u)\sum_{j=1}^N\frac{A_{ij}^N}{N}\delta_{j/N}(dv),\qquad u\in Q.
\]
\end{definition}

For simplicity of notation, write $\eta_N^{A^N}:=(\eta_{u,N}^{A^N})_{u\in Q}$. We impose the following assumptions throughout Sections 2--5.
\begin{ass}\label{ass:basic}
The interaction kernel $K$ and the confining potential $V$ satisfy:
\begin{enumerate}
\item[(i)]
$K\in C^4(\mathbb R^d)\cap W^{2,\infty}(\mathbb R^d)$.

\item[(ii)]
$V\in C^2(\mathbb R^d)$ is nonnegative, $V(x)\to\infty~\text{as }|x|\to\infty$,
and $Z=\int_{\mathbb R^d}e^{-V(x)}\,dx<\infty.$

\item[(iii)]
There exist a constant $m>0$, such that
\begin{equation}\label{eq:sec5-dissipativity}
(\nabla V(x)-\nabla V(y))\cdot(x-y)\ge m|x-y|^2,\qquad x,y\in\mathbb R^d.
\end{equation}

\item[(iv)]
There exists a constant $C_V>0$, such that
\[|\nabla V(x)|^2\leq C_V(1+V(x)),\qquad x\in\mathbb R^d,\]
and
\[\sup_{\theta\in[0,1]}\left|\nabla^2V(\theta x+(1-\theta)y)\right|^2\leq C_V(1+V(x)+V(y)),\qquad x,y\in\mathbb R^d.\]
\item[(v)]  For any $\alpha, \beta > 0$, there exists a constant $C_{\alpha, \beta} > 0$ such that if $|y| \leq \alpha |x| + \beta$, then
$$
(1 + |x|) (|\nabla V(y)| + |\nabla^2 V(y)|) \leq C_{\alpha, \beta} (1 + V(x)).
$$
\end{enumerate}
\end{ass}
\begin{remark}\label{rem:LSI-from-convexity}
Since $V\in C^2(\mathbb R^d)$, Assumption~\ref{ass:basic}(iii) is equivalent to
$\nabla^2V(x)\ge mId$ for every $x\in\mathbb R^d$. Hence the Bakry--\'Emery criterion implies that the Gibbs measure
$\mu_\infty(dx)=Z^{-1}e^{-V(x)}dx$ satisfies the logarithmic Sobolev inequality \eqref{logsobolev}.
\end{remark}
\begin{remark}\label{shenqideremark}
Assumption~\ref{ass:basic}(iii)--(iv) implies $|\Delta V(x)|\le C(1+V(x)),~|\nabla V(x)|^2\ge cV(x)-C.$
\end{remark}
\begin{ass}\label{ass:basicgraph}
\begin{enumerate}
\item[(i)] The map $Q\ni u \rightarrow \bar{\mu}_u(0) = \mathscr{L}(\bar{X}_u^0) \in \mathscr{P}_V(\mathbb{R}^d )$ is measurable. There exists some $\bar{k }\in (0, \infty)$ such that
$$\sup_{u\in Q}\mathbb{E}|\bar{X}_u^0|^{2+\bar{k}}<\infty.$$
\item[(ii)] The interaction matrices satisfy
\begin{equation}\label{eq:row-square-constant}
C_A^2:=\sup_{N\ge1}\sup_{1\le i\le N}
\frac1N\sum_{j=1}^N(A_{ij}^N)^2<\infty.
\end{equation}
\end{enumerate}
\end{ass}
\begin{proposition}\label{guanjianjiashe} \cite[Proposition~2.6]{Yangwang}
The discrete digraph measures $\{\eta_N^{A^N}\}_{N\ge1}$ form a deterministic empirical approximation of a digraph measure $\eta=(\eta_u)_{u\in Q}\in\mathcal B(Q,\mathcal M_+(Q))\cap C(Q,\mathcal M_+(Q))$. That is,
\begin{equation}\label{guanjian1}
d_\infty(\eta_N^{A^N},\eta)\to0,\qquad N\to\infty.
\end{equation}
\end{proposition}

\begin{remark}
Kuehn and Xu \cite[Lemma~5.6]{Kuehn2022} construct deterministic empirical approximations of continuous digraph measures in $d_\infty$.
For stochastic particle systems, Kuehn and Pulido~\cite[Theorem~3]{Kuehn} assume convergence of the digraph measures
associated with given matrix sequences, together with uniform row-square bounds, to establish a mean-field limit on finite time
intervals. In our setting, \eqref{guanjian1} controls the graph approximation error uniformly over particle labels in the
uniform-in-time estimate of Theorem~\ref{thm:sec5-uniform-chaos}.

For an example satisfying both \eqref{eq:row-square-constant}
and \eqref{guanjian1}, let $u\mapsto\eta_u$ be continuous in $d_{BL}$ and suppose that $\eta_u(dv)=w_u(v)\,dv$ with
$\sup_{u\in Q}\|w_u\|_{L^2(Q)}<\infty$. Set $A_{ij}^N=N\eta_{i/N}(Q_j^N)$. By Cauchy--Schwarz inequality,
$\frac{1}{N}\sum_{j=1}^N(A_{ij}^N)^2 \leq \|w_{i/N}\|_{L^2(Q)}^2.$
Moreover, since $|v-j/N|\leq N^{-1}$ for $v\in Q_j^N$, the definition of $d_{BL}$ gives
$$
d_{BL}(\eta_{u,N}^{A^N},\eta_u) \leq \frac{\eta_{i/N}(Q)}{N}+d_{BL}(\eta_{i/N},\eta_u), \qquad u\in Q_i^N.
$$
The right-hand side tends to zero uniformly in $u$ by the
uniform mass bound and the continuity of $u\mapsto\eta_u$ on $Q$.
\end{remark}

\begin{lemma}\label{lem:eta-L2-operator}
Assume Assumption~\ref{ass:basicgraph}(ii). Then, for every $u\in Q$, $\eta_u$ is absolutely continuous with respect to Lebesgue measure and has an $L^2(Q)$ density. Moreover, the fiber operator $(\mathcal T_\eta f)(u):=\int_Q f(v)\,\eta_u(dv)$
defines a bounded operator on $L^2(Q)$ and
\begin{equation}\label{eq:eta-L2-operator}
\|\mathcal T_\eta f\|_{L^2(Q)}
\le C_{\eta,2}\|f\|_{L^2(Q)},
\qquad
C_{\eta,2}:=\|\mathcal T_\eta\|_{L^2(Q)\to L^2(Q)}\le C_A.
\end{equation}
\end{lemma}

The above framework naturally leads to a heterogeneous measure-valued dynamics indexed by the graph label space $Q=[0,1]$. For each graph label $u\in Q$, let $\bar{\mu}_{u,t}$ denote the probability law of (\ref{sec1-eq1.2}), which is associated with the state variable corresponding to the node label $u$ at time $t$. We collect these parametrized probability measures into the family
$\boldsymbol{\mu}_t=(\bar{\mu}_{u,t})_{u\in Q}$.

Although the averaged marginal $\bar{\mu}_t=\int_Q \bar{\mu}_{u,t}\,du$
provides a macroscopic description of the whole population, it is
generally not a closed dynamical variable in the presence of
heterogeneous directed interactions. Indeed, the interaction force
acting on a given node $u$ depends on the whole family
$(\bar{\mu}_{v,t})_{v\in Q}$ through the digraph measure $\eta$. To this end, we define the interaction drift associated with
$\boldsymbol{\mu}\in \mathscr P_V(Q)$ by
\begin{equation}\label{eq:parametrized-FP1}
b_u[\boldsymbol{\mu}](x)=-\frac{\sigma^2}{2}\nabla V(x)-\kappa\int_Q\int_{\mathbb R^d}(\nabla K(x-y)+K(x-y)\nabla V(y))\,\mu_v(dy)\,\eta_u(dv),\qquad u\in Q .
\end{equation}
The evolution of the heterogeneous system is then governed by the
following parametrized McKean--Vlasov Fokker--Planck equation
\begin{equation}\label{eq:parametrized-FP}
\partial_t\bar{\mu}_{u,t}
=\frac{\sigma^2}{2}\Delta_x\bar{\mu}_{u,t}-\nabla_x\cdot
\left(b_u[\boldsymbol{\mu}_t]\bar{\mu}_{u,t}\right),\qquad u\in Q .
\end{equation}
The macroscopic equation introduced in (\ref{sec1-eq1.03})
is recovered by integrating \eqref{eq:parametrized-FP} with respect to
the graph label variable $u$ over $Q$.
\begin{lemma}\label{lem:sec2-drift-estimates}
Under Assumptions~\ref{ass:basic}, let
$\boldsymbol{\mu}=(\mu_v)_{v\in Q}\in \mathscr P_V(Q)$ and define
\[M_{\nabla V}(\boldsymbol\mu):=\sup_{v\in Q}\int_{\mathbb R^d}|\nabla V(z)|\,\mu_v(dz)<\infty.\]
Then, for every $x,y\in\mathbb R^d$ and $u\in Q$,
\begin{equation}\label{eq:sec5-drift-dissipative}
\left(b_u[\boldsymbol{\mu}](x)-b_u[\boldsymbol{\mu}](y)\right)\cdot(x-y)
\le-\gamma_{\boldsymbol\mu}|x-y|^2,
\end{equation}
where $\gamma_{\boldsymbol\mu}:=\frac{\sigma^2}{2}m-\kappa\|\eta\|\left(\|D^2K\|_\infty+\|\nabla K\|_\infty M_{\nabla V}(\boldsymbol\mu)\right).$
\end{lemma}

\section{Well-posedness of the heterogeneous McKean--Vlasov characteristic flow}\label{sec3}
We now construct the stochastic characteristic flow associated with \eqref{eq:parametrized-FP}. Let
$\boldsymbol\mu^0=(\bar\mu_{u,0})_{u\in Q}\in \mathscr P_V(Q)$ be a measurable initial family and set $M_{V,0}:=\sup_{u\in Q}\int_{\mathbb R^d}(1+V(x))\,\bar\mu_{u,0}(dx)<\infty$. For an adapted stochastic field $X(t,x,u)$ and every $u\in Q$, define its associated deterministic law by
\begin{equation}\label{eq:sec3-expected-pushforward}
\mathfrak m[X]_{u,t}
:=\mathbb E\bigl[X(t,\cdot,u)_{\#}\bar\mu_{u,0}\bigr],
\end{equation}
that is, for every bounded Borel function $\varphi$, $\langle\varphi,\mathfrak m[X]_{u,t}\rangle=\mathbb E\int_{\mathbb R^d}\varphi(X(t,x,u))\,\bar\mu_{u,0}(dx).$
Thus \eqref{eq:sec3-expected-pushforward} is an expected push-forward. We say that $X$ is a mean-field characteristic flow if
\begin{align}\label{sec3-cauthy}
X(t,x,u)
={}&x-\frac{\sigma^2}{2}\int_0^t\nabla V(X(s,x,u))\,ds+\sigma B(t)-\kappa\int_0^t\int_Q\int_{\mathbb R^d}
\Bigl[\nabla K(X(s,x,u)-y)\notag\\
&
+K(X(s,x,u)-y)\nabla V(y)\Bigr]
\mathfrak m[X]_{v,s}(dy)\,\eta_u(dv)\,ds.
\end{align}
We first introduce the weighted spatial configuration space
\[
\mathcal S:=\left\{s\in C(\mathbb R^d;\mathbb R^d):
\sup_{x\in\mathbb R^d}\frac{|s(x)-x|}{1+|x|}<\infty\right\},
\]
with $d_{\mathcal S}(s,\widetilde s):=\sup_{x\in\mathbb R^d}\frac{|s(x)-\widetilde s(x)|}{1+|x|}.$
For $T>0$, let $\mathcal X_T$ be the class of jointly measurable adapted fields
$X:[0,T]\times\mathbb R^d\times Q\to\mathbb R^d$ such that, for every $u\in Q$, the map $(t,x)\mapsto X(t,x,u)$ is almost surely continuous, $X(t,\cdot,u)\in\mathcal S$, and
\begin{equation}\label{eq:sec3-XT-norm}
\sup_{u\in Q}\mathbb E\Big[\sup_{0\le t\le T} d_{\mathcal S}\bigl(X(t,\cdot,u),\operatorname{Id}\bigr)^2\Big]<\infty.
\end{equation}
For differences we use the corresponding uniform norm
\[
\|X-\widetilde X\|_{\mathcal X_T}:=\sup_{u\in Q}\Big(\mathbb E\Big[\sup_{0\le t\le T}\sup_{x\in\mathbb R^d}\frac{|X(t,x,u)-\widetilde X(t,x,u)|^2}{(1+|x|)^2}\Big]\Big)^{1/2}.
\]

\begin{theorem}\label{sec3-thm-wellposedness}
Let Assumption~\ref{ass:basic} hold, and let $\boldsymbol\mu^0=(\bar\mu_{u,0})_{u\in Q}\in\mathscr P_V(Q)$. For every $T>0$, there exists a stochastic characteristic flow $X\in\mathcal X_T$ satisfying \eqref{sec3-cauthy}, which is pathwise unique for each fixed $u\in Q$. Moreover, there exists a constant $C>0$, such that
\begin{equation}\label{eq:PV-priori}
\sup_{u\in Q}
\int_{\mathbb R^d}(1+V(x))\,\bar\mu_{u,t}(dx)
\le C e^{Ct}M_{V,0},
\qquad t\ge0.
\end{equation}
\end{theorem}
The characteristic flow yields the following well-posedness result for \eqref{eq:parametrized-FP}.
\begin{theorem}\label{sec3-thm-weak-solution}
Under the Assumptions of Theorem~\ref{sec3-thm-wellposedness}, the law family $\boldsymbol{\bar\mu}_t=(\bar\mu_{u,t})_{u\in Q}$ associated with the characteristic flow is the unique weak solution of \eqref{eq:parametrized-FP} with initial family $\boldsymbol\mu^0$ satisfying $t\mapsto\mu_{u,t}$ is weakly continuous for each $u\in Q$ and
\[
\sup_{0\le t\le T}\sup_{u\in Q} \int_{\mathbb R^d}(1+V(x))\,\mu_{u,t}(dx)<\infty,\qquad T>0.
\]
Moreover, \eqref{eq:PV-priori} holds, and $\bar\mu_t:=\int_Q\bar\mu_{u,t}\,du$ satisfies \eqref{sec1-eq1.03}.
\end{theorem}

\begin{corollary}\label{corollary-eq:apriori-expected-V}
Under the Assumptions of Theorem~\ref{sec3-thm-wellposedness}, let $p\ge1$ and assume that $M_{p,0}:=\sup_{u\in Q}\int_{\mathbb R^d}|x|^p\,\bar\mu_{u,0}(dx)<\infty.$
Then $\bar\mu_{u,t}\in\mathscr P_p(\mathbb R^d)$, and there exists $C_p>0$ such that
\begin{equation}\label{eq:apriori-expected-p}
\sup_{u\in Q} \int_{\mathbb R^d}(1+|x|^p)\,\bar\mu_{u,t}(dx) \le C_p e^{C_p t}(1+M_{p,0}), \qquad t\ge0.
\end{equation}
\end{corollary}

\section{Long Time Behavior of the Heterogeneous Digraph McKean--Vlasov Equation}\label{sec4}

\begin{ass}\label{ass:label-regularity}
There exists a constant $L_0>0$ such that
\begin{equation}\label{eq:initial-label-Lip}
\|\bar\mu_{u,0}-\bar\mu_{v,0}\|_{BL_V^*}
\le L_0|u-v|,
\qquad u,v\in Q.
\end{equation}
\end{ass}

For signed measures of zero total mass, we use the quotient seminorm
\begin{equation}\label{eq:BLV-quotient}
\|\varphi\|_{\dot{BL}_V}:=\inf_{c\in\mathbb R}\|\varphi-c\|_{BL_V}.
\end{equation}
If \(\sigma(\mathbb R^d)=0\), then
\begin{equation}\label{eq:BLV-quotient-duality}
|\langle\varphi,\sigma\rangle|\le
\|\varphi\|_{\dot{BL}_V}\|\sigma\|_{BL_V^*}.
\end{equation}

\subsection{Global Entropy Decay of the Vlasov--Fokker--Planck Equation}
We begin by establishing the long time decay of the global relative entropy for the heterogeneous digraph McKean--Vlasov equation. Define
\begin{equation}\label{eq:global-entropy-functional}
\mathcal E(t):=\int_Q\mathrm{KL}(\bar\mu_{u,t}\|\mu_\infty)\,du.
\end{equation}
\begin{theorem}\label{thm:digraph_stability}
Assume Assumption~\ref{ass:basic} and Assumption~\ref{ass:basicgraph}, and suppose that $\boldsymbol\mu^0\in\mathscr P_V(Q)$ and $\mathcal E(0)<\infty$. If
$\kappa\|K\|_\infty C_{\eta,2}<\frac{\sigma^2}{2},$ then
\begin{equation}\label{eq:global-decay}
\mathcal E(t)\le e^{-\alpha t}\mathcal E(0),\qquad
\alpha:=2\lambda_{LSI}\bigl(\frac{\sigma^2}{2}-\kappa\|K\|_\infty C_{\eta,2}\bigr)>0.
\end{equation}
Moreover,
\begin{equation}\label{eq:entropy-TV-decay}
\int_Q\|\bar\mu_{u,t}-\mu_\infty\|_{TV}\,du
\le \sqrt{2\mathcal E(0)}\,e^{-\alpha t/2}.
\end{equation}
\end{theorem}
The rate $\alpha$ is positive when the Langevin dissipation $\sigma^2/2$ exceeds the upper bound $\kappa\|K\|_\infty C_{\eta,2}$ on the contribution of the directed interaction. At fixed network and kernel, increasing $\sigma$ raises this lower bound on the decay rate, while increasing $\kappa$ reduces it whenever $\|K\|_\infty C_{\eta,2}>0$.

\subsection{Long Time Behavior of the \texorpdfstring{$N$}{N}-Particle System}
\label{sec5-particle-stability}
The entropy method developed in the previous section yields exponential convergence of the macroscopic heterogeneous digraph McKean--Vlasov equation toward the Gibbs equilibrium in relative entropy. This argument is intrinsically continuous: it relies on the absolute continuity of the density with respect to the Gibbs measure $\mu_\infty$ and is therefore not directly applicable to empirical particle measures of the form
$$\bar{\mu}_t^N=\frac{1}{N}\sum_{i=1}^{N}\delta_{X_i(t)},\qquad t\ge0.$$
Indeed, in general $\bar{\mu}_{t}^{N}$ is singular with respect to $\mu_\infty$, and hence $\mathrm{KL}(\bar{\mu}_{t}^{N}\|\mu_\infty)=+\infty$. Furthermore, the non-symmetric nature of the heterogeneous digraph interactions prevents the use of standard entropy dissipation inequalities due to the lack of a global gradient flow structure in the presence of non-potential forces. The purpose of this section is to obtain a long time stability estimate in a distance that is well-defined for both smooth probability densities and empirical measures. To overcome the challenges posed by the non-symmetric digraph couplings, we work with a weighted bounded Lipschitz distance and employ a duality argument based on the backward Kolmogorov equation, which effectively linearizes the error propagation and isolates the non-linear network residuals.

\subsubsection{Some a priori estimates}

For a family of probability measures $\boldsymbol{\nu}=(\nu_u)_{u\in Q}$, define
\begin{equation}\label{eq:sec5-drift}
b_u[\boldsymbol{\nu}](x):=-\frac{\sigma^2}{2}\nabla V(x)-\kappa\int_Q\int_{\mathbb R^d}\left(\nabla K(x-y)+K(x-y)\nabla V(y)\right)\nu_v(dy)\eta_u(dv).
\end{equation}
The generator associated with the frozen measure path $\boldsymbol{\nu}$ is
\begin{equation}\label{eq:sec5-generator}
\mathcal L_{\boldsymbol{\nu},u}\varphi(x):=\frac{\sigma^2}{2}\Delta\varphi(x)+b_u[\boldsymbol{\nu}](x)\cdot\nabla\varphi(x).
\end{equation}
\begin{lemma}\label{lem:sec5-Phi-BLV}
Let Assumption~\ref{ass:basic} hold. For fixed $x\in\mathbb R^d$, define
$$
\Phi_x(y):=\nabla K(x-y)+K(x-y)\nabla V(y),\qquad y\in\mathbb R^d.
$$
Then $\Phi_x\in BL_V(\mathbb R^d;\mathbb R^d)$ and there exists a constant $C>0$, independent of $x$, such that
\begin{equation}\label{eq:sec5-Phi-BLV}
\|\Phi_x\|_{BL_V}\le C.
\end{equation}
\end{lemma}

\begin{lemma}\label{lem:sec5-drift-estimates}
Under Assumption \ref{ass:basic}, there exists a constant $C_D>0$ such that, for all admissible families $\boldsymbol{\mu}$, $\boldsymbol{\nu}\in \mathscr P_V(Q)$,
\begin{equation}\label{eq:sec5-drift-measure-Lip}
\sup_{u\in Q}\sup_{x\in\mathbb R^d}|b_u[\boldsymbol{\mu}](x)-b_u[\boldsymbol{\nu}](x)|\le C_D\kappa\|\eta\|\sup_{u\in Q}\|\mu_u-\nu_u\|_{BL_V^*}.
\end{equation}
\end{lemma}
Before studying the backward Kolmogorov equation, we first establish a Lyapunov estimate for the frozen diffusion.
\begin{lemma}\label{lem:sec5-lyapunov}
Assume that $\sup_{u\in Q}\int_{\mathbb R^d}(1+V(x))\,\bar\mu_{u,0}(dx)\le M_0<\infty$. There exist constants $\kappa_L(M_0)>0$ and $M_*=M_*(M_0)<\infty$ such that, for $0<\kappa<\kappa_L(M_0)$,
\begin{equation}\label{eq:sec5-uniform-moment}
\sup_{t\ge0}\sup_{u\in Q}\int_{\mathbb R^d}(1+V(x))\,\bar\mu_{u,t}(dx)\le M_*.
\end{equation}
If $(Y_t^{s,x,u})_{t\ge s}$ solves
\[
dY_t^{s,x,u}=b_u[\bar{\boldsymbol\mu}_t](Y_t^{s,x,u})\,dt+\sigma\,dB_t,\qquad
Y_s^{s,x,u}=x,\quad t\ge s,
\]
then there exist $C_L,\omega_L>0$, uniformly for $0<\kappa<\kappa_L(M_0)$, such that
\begin{equation}\label{eq:sec5-lyapunov}
\mathbb E[1+V(Y_t^{s,x,u})]
\le C_L\bigl(1+e^{-\omega_L(t-s)}V(x)\bigr),\qquad t\ge s.
\end{equation}
\end{lemma}

\subsubsection{Backward dual equation}

Fix $T>0$ and let
$(\bar{\boldsymbol{\mu}}_t)_{0\le t\le T}$
be the limiting measure path. For $0\le s\le T$, let
$Y^{s,x,u}$ denote the frozen diffusion
\[
dY_r=b_u[\bar{\boldsymbol\mu}_r](Y_r)\,dr+\sigma\,dB_r, \qquad Y_s=x,
\]
and define $P_{s,T}^u\varphi(x):=\mathbb E\bigl[\varphi(Y_T^{s,x,u})\bigr].$ Equivalently, $\psi_u(s,x):=P_{s,T}^u\varphi(x)$ solves
\begin{equation}\label{eq:sec5-backward}
\begin{cases}
\partial_s\psi_u(s,x)+\mathcal L_{\bar{\boldsymbol{\mu}}_s,u}\psi_u(s,x)=0,&0\le s<T,\\\psi_u(T,x)=\varphi(x).
\end{cases}
\end{equation}

\begin{lemma}\label{lem:sec5-backward-wellposed}
Let $M_0$ and $M_*$ be as in Lemma~\ref{lem:sec5-lyapunov}. Suppose $0<\kappa<\kappa_L(M_0)$. Assume
\begin{equation}\label{eq:gamma-star-positive}
\gamma_*:=\frac{\sigma^2}{2}m-\kappa\|\eta\|
\left(\|D^2K\|_\infty+\|\nabla K\|_\infty\sqrt{C_VM_*}\right)>0.
\end{equation}
Then there exist a constant $C_B>0$ uniformly for $0<\kappa<\kappa_L(M_0)$ with $\gamma_*>0$, and a rate $\lambda_B:=\min\left\{\frac{2\gamma_*}{3},\omega_L\right\}>0$
such that
\begin{align}\label{eq:sec5-backward-quotient}
\|P_{s,T}^u\varphi\|_{\dot{BL}_V}
\le C_Be^{-\lambda_B(T-s)}\|\varphi\|_{BL_V}, \qquad s<T.
\end{align}
For $s<T$, $P_{s,T}^u\varphi\in C^1(\mathbb R^d)$ and
\begin{align}\label{eq:sec5-backward-gradient}
|\nabla P_{s,T}^u\varphi(x)|
&\le C_Be^{-\gamma_*(T-s)}(1+V(x))\|\varphi\|_{BL_V},\qquad s<T.
\end{align}
\end{lemma}

\begin{lemma}\label{lem:sec5-dual-representation}
Assume that the conditions of Lemma~\ref{lem:sec5-backward-wellposed} hold. Let $\bar{\boldsymbol{\mu}}_t$ and $\bar{\boldsymbol{\nu}}_t$ be two weak solutions of the parametrized heterogeneous digraph McKean--Vlasov equation \eqref{eq:parametrized-FP}.  Assume that, for every $T>0$,
\[\sup_{0\le s\le T}\sup_{u\in Q}\int_{\mathbb R^d}(1+V(x))\bigl(\bar\mu_{u,s}+\bar{\nu}_{u,s}\bigr)(dx)<\infty.\]
Then, for every $\varphi\in BL_V$ and every $u\in Q$,
\begin{align}\label{eq:sec5-dual-representation}
\left\langle\varphi,\bar{\mu}_{u,T}-\bar{\nu}_{u,T}\right\rangle={}&\left\langle\psi_u^{T,\varphi}(0,\cdot),\bar{\mu}_{u,0}-\bar{\nu}_{u,0}
\right\rangle\\
&+\int_0^T\left\langle\left(b_u[\bar{\boldsymbol{\mu}}_s]-b_u[\bar{\boldsymbol{\nu}}_s]\right)\cdot\nabla\psi_u^{T,\varphi}(s,\cdot),
\bar{\nu}_{u,s}\right\rangle ds\rev{.}\notag
\end{align}
\end{lemma}

The previous lemmas provide all the ingredients required for the stability analysis. Indeed, the dual representation formula reduces the comparison of two solutions to the difference of their drifts, while the weighted estimate for the backward equation and the Lipschitz continuity of the drift allow us to close the estimate. As a consequence, the limiting heterogeneous digraph McKean--Vlasov equation is exponentially contractive in the weighted bounded Lipschitz distance.
\begin{theorem}\label{thm:sec5-macro-contractivity}
Let $\bar{\boldsymbol\mu}_t$ and $\bar{\boldsymbol\nu}_t$ be two solutions of \eqref{eq:parametrized-FP} satisfying the hypotheses of Lemma~\ref{lem:sec5-lyapunov} with a common $M_0$.  Assume $0<\kappa<\kappa_L(M_0)$, $\gamma_*>0$, and
$$
\lambda:=\lambda_B-C_D C_B\kappa\|\eta\|M_*>0,
$$
where $C_D$ is the drift constant from Lemma~\ref{lem:sec5-drift-estimates}, and $C_B$ and $\lambda_B$ are from Lemma~\ref{lem:sec5-backward-wellposed}.
Then
\begin{equation}\label{eq:sec5-macro-contractivity}
\sup_{u\in Q}\|\bar\mu_{u,t}-\bar\nu_{u,t}\|_{BL_V^*}
\le C_Be^{-\lambda t}
\sup_{u\in Q}\|\bar\mu_{u,0}-\bar\nu_{u,0}\|_{BL_V^*}.
\end{equation}
In particular, since $\mu_\infty\propto e^{-V}$ is stationary,
\begin{equation}\label{eq:sec5-macro-equilibrium}
\sup_{u\in Q}\|\bar\mu_{u,t}-\mu_\infty\|_{BL_V^*}
\le C_Be^{-\lambda t}\sup_{u\in Q}\|\bar\mu_{u,0}-\mu_\infty\|_{BL_V^*}.
\end{equation}
\end{theorem}

\begin{lemma}\label{lem:sec5-label-regularity}
Suppose that Assumption~ \ref{ass:label-regularity} hold. Assume also the hypotheses of Lemma~\ref{lem:sec5-lyapunov} and Theorem~\ref{thm:sec5-macro-contractivity}. For $r\ge0$, define
\[\omega_\mu(r):=\sup_{t\ge0}\sup_{\substack{u,v\in Q\\ |u-v|\le r}}
\|\bar\mu_{u,t}-\bar\mu_{v,t}\|_{BL_V^*}.\]
Then
\begin{equation}\label{eq:sec5-label-regularity}
\lim_{r\downarrow0}\omega_\mu(r)=0.
\end{equation}

\end{lemma}
For brevity, write \(\eta:=(\eta_u)_{u\in Q}\), and
\[d_N:=d_\infty(\eta_N^{A^N},\eta)=\sup_{u\in Q}d_{BL}(\eta_{u,N}^{A^N},\eta_u).\]
We also set
\begin{equation}\label{eq:graph-error-modulus}
\Theta_\mu(r):=\inf_{0<\delta\le1}
\left\{\omega_\mu(\delta)+r\left(1+\frac{\omega_\mu(\delta)}{\delta}\right)\right\},\qquad r\ge0.
\end{equation}
By \eqref{eq:sec5-label-regularity}, $\Theta_\mu(r)\to0$ as $r\downarrow0$.

\subsubsection{Uniform-in-time propagation of chaos}
For $u_i=i/N$, let
$\{\widetilde X_i\}_{i=1}^N$ be the independent nonlinear processes satisfying
\begin{equation}\label{eq:sec5-nonlinear-particle}
d\widetilde X_i(t)=b_{u_i}[\bar{\boldsymbol\mu}_t](\widetilde X_i(t))\,dt+\sigma\,dB_i(t),
\qquad
\widetilde X_i(0)=X_i^0,
\qquad i=1,\ldots,N,
\end{equation}
where the initial variables $\{\widetilde X_i(0)\}_{i=1}^N$ are independent,
with $\mathscr L(\widetilde X_i(0))=\bar\mu_{u_i,0}$, and are independent
of the mutually independent Brownian motions $\{B_i\}_{i=1}^N$.
We couple each $\widetilde X_i$ with $X_i$ using the same
initial variable and Brownian motion. Set
\[
\widetilde\mu_t^N:=\frac1N\sum_{i=1}^N\delta_{\widetilde X_i(t)},
\qquad
\bar\mu_t^{(N)}:=\frac1N\sum_{i=1}^N\bar\mu_{u_i,t}.
\]
We first establish uniform exponential moment bounds for the limiting dynamics and the coupled particle systems.

\begin{lemma}\label{lem:sec5-exp-lyapunov}

Suppose that Assumptions~\ref{ass:basic} and \ref{ass:basicgraph} hold and that, for some $b_0>0$,
\begin{equation}\label{eq:initial-gaussian-moment}
\sup_{u\in Q}\int_{\mathbb R^d}e^{b_0|x|^2}\,\bar\mu_{u,0}(dx)<\infty.
\end{equation}
For each $N\ge1$, assume that $X_1^0,\ldots,X_N^0$ are independent with $\mathscr L(X_i^0)=\bar\mu_{u_i,0}$, where $u_i=i/N$.
Take $M_0$ and $\kappa_L(M_0)$ as in Lemma~\ref{lem:sec5-lyapunov} and fix $L_G>0$. Set
\[
\kappa_E:=\min\left\{\frac{\kappa_L(M_0)}{2},
\frac{\sigma^2m}{8\sqrt{2}(1+C_A L_G)}\right\}.
\]
For $0<\kappa\le\kappa_E$, one take $a_0=\min\{b_0,m/16\}$. There exists $C>0$, independent of $t$ and $N$, such that
\begin{equation}\label{eq:sec5-mf-gaussian}
\sup_{t\ge0}\sup_{u\in Q}\int_{\mathbb R^d}e^{a_0|x|^2}\,\bar\mu_{u,t}(dx)\le C.
\end{equation}
Moreover, let $
Z_N(t):=1+\frac1N\sum_{i=1}^N\bigl(|X_i(t)|^2+|\widetilde X_i(t)|^2\bigr).$ There exists $a>0$ satisfying
\begin{equation}\label{eq:sec5-exp-a-choice}
4a<\min\{a_0,b_0\},
\end{equation}
for which
\begin{equation}\label{eq:sec5-particle-exp-moment}
\sup_{N\ge1}\sup_{t\ge0}\mathbb E e^{2aZ_N(t)}<\infty.
\end{equation}
\end{lemma}
We next estimate the sampling error. Define
\begin{equation}\label{eq:sec5-sampling-error}
\varepsilon_N^{\rm sam}:=\sup_{t\ge0}\mathbb E\Big\|
\frac1N\sum_{i=1}^N\bigl(\delta_{\widetilde X_i(t)}-\bar\mu_{u_i,t}\bigr)\Big\|_{BL_V^*}.
\end{equation}

\begin{lemma}\label{lem:sec5-sampling}
Under the Assumptions of Lemma~\ref{lem:sec5-label-regularity}, \ref{lem:sec5-exp-lyapunov},
\begin{equation}\label{eq:sec5-sampling-convergence}
\varepsilon_N^{\rm sam}\to 0,
\qquad N\to\infty.
\end{equation}
Moreover,
\begin{equation}\label{eq:sec5-label-riemann}
\sup_{t\ge0}\|\bar\mu_t^{(N)}-\bar\mu_t\|_{BL_V^*}
\le \omega_\mu(1/N)\to0.
\end{equation}
\end{lemma}

We now establish the main result of this section.
\begin{theorem}\label{thm:sec5-uniform-chaos}
Suppose that Assumptions~\ref{ass:basic}, \ref{ass:basicgraph}, and \ref{ass:label-regularity} hold, together with \eqref{eq:initial-gaussian-moment} for some $b_0>0$. For each $N\ge1$, let $X_1^0,\ldots,X_N^0$ be independent with $\mathscr L(X_i^0)=\bar\mu_{u_i,0}$, where $u_i=i/N$. There exists $\kappa_*>0$, such that
for  $0<\kappa<\kappa_*$ and every $p>2$,
\begin{equation}\label{eq:sec5-uniform-chaos}
\sup_{t\ge0}\mathbb E\|\bar\mu_t^N-\bar\mu_t\|_{BL_V^*}
\le C_pN^{-1/2+1/p}
+C\,\Theta_\mu(d_N)
+\varepsilon_N^{\rm sam}+\omega_\mu(1/N),
\end{equation}
where $C_p,C>0$ are independent of $N$ and $t$. Consequently,
\[
\lim_{N\to\infty}\sup_{t\ge0}\mathbb E\|\bar\mu_t^N-\bar\mu_t\|_{BL_V^*}=0.
\]
\end{theorem}

Theorem~\ref{thm:digraph_stability} compares $\kappa\|K\|_\infty C_{\eta,2}$ with $\sigma^2/2$ because the limiting entropy estimate controls the interaction through the deterministic fiber operator $\mathcal T_\eta$. The finite-particle estimate in Theorem~\ref{thm:sec5-uniform-chaos} also controls the growth of the coupled particle configurations. Its proof uses an exponential moment bound to absorb a random coefficient of size $\kappa\sqrt{Z_N(t)}$ in the coupling estimate. This leads to a different sufficient restriction on $\kappa$. The threshold uses the uniform row bound $C_A$ for the graph sequence and applies to every $N$. By rescaling time as $\tau=\sigma^2t$, the effective interaction strength becomes $\kappa/\sigma^2$. Thus, with the other data
fixed, a sufficient threshold is $\kappa_*(\sigma)=\sigma^2\kappa_*(1)$.

Finally, we obtain the following long time estimate for the empirical particle system.
\begin{corollary}\label{thm:sec5-practical-stability}
Under the assumptions of Theorem~\ref{thm:sec5-uniform-chaos}, let $0<\kappa<\kappa_*$. For every $p>2$ there are constants $C_p,C>0$, independent of $N$, such that for each fixed $N$,
\[
\limsup_{t\to\infty}
\mathbb E\|\bar\mu_t^N-\mu_\infty\|_{BL_V^*}
\le C_pN^{-1/2+1/p}+C\,\Theta_\mu(d_N)+\varepsilon_N^{\rm sam}+\omega_\mu(1/N).
\]
Therefore,
\begin{align}\label{eq:sec5-practical-limsup}
\lim_{N\to\infty}\limsup_{t\to\infty}
\mathbb E\|\bar\mu_t^N-\mu_\infty\|_{BL_V^*}=0.
\end{align}
\end{corollary}

\section{Proofs}\label{sec5}
\begin{proof}[\textbf{Proof of Lemma \ref{lem:eta-L2-operator}}]
Fix $u\in Q$. For $u\in Q_i^N$, define $W_{u,N}(v):=\sum_{j=1}^N A_{ij}^N I_{Q_j^N}(v),~ v\in Q.$
By \eqref{eq:row-square-constant},
\[
\|W_{u,N}\|_{L^2(Q)}^2=\frac1N\sum_{j=1}^N(A_{ij}^N)^2 \le C_A^2,
\]
uniformly in $u$ and $N$. Let $f\in C(Q)$ and let $\omega_f(r):=\sup_{|v-w|\le r}|f(v)-f(w)|$. Since\[\int_Q f(v)\,\eta_{u,N}^{A^N}(dv)=\frac1N\sum_{j=1}^N A_{ij}^N f(j/N),\]
we obtain
\begin{align*}
\left|\int_Q f(v)\,\eta_{u,N}^{A^N}(dv)-\int_Q f(v)W_{u,N}(v)\,dv\right|
\le \omega_f(1/N)\frac1N\sum_{j=1}^N|A_{ij}^N| \le C_A\omega_f(1/N)\to 0,
\end{align*}
where the last inequality follows from Cauchy--Schwarz inequality. Since
$d_\infty(\eta_N^{A^N},\eta)\to0$, for every fixed $u$,
\[
\int_Q f(v)W_{u,N}(v)\,dv \longrightarrow \int_Q f(v)\,\eta_u(dv).
\]
Therefore
\[
\left|\int_Q f(v)\,\eta_u(dv)\right| \le C_A\|f\|_{L^2(Q)},\qquad f\in C(Q).
\]
By density of $C(Q)$ in $L^2(Q)$ and the Riesz representation theorem, $\eta_u$ has an $L^2(Q)$ density $W_u$ with
$\|W_u\|_{L^2(Q)}\le C_A$. Hence, for $f\in L^2(Q)$,
\[
|(\mathcal T_\eta f)(u)|=\left|\int_Q f(v)W_u(v)\,dv\right|\le C_A\|f\|_{L^2(Q)}.
\]
Integrating over $u\in Q$ yields
$\|\mathcal T_\eta f\|_{L^2(Q)}\le C_A\|f\|_{L^2(Q)}$.
\end{proof}
\begin{proof}[\textbf{Proof of Lemma \ref{lem:sec2-drift-estimates}}]
From \eqref{eq:parametrized-FP1},
\begin{align*}
\left(b_u[\boldsymbol{\mu}](x)-b_u[\boldsymbol{\mu}](y)\right)\cdot(x-y)
&=-\frac{\sigma^2}{2}(\nabla V(x)-\nabla V(y))\cdot(x-y)\\
&\quad-\kappa\int_Q\int_{\mathbb R^d}\left(\nabla K(x-z)-\nabla K(y-z)\right)\cdot(x-y)\mu_v(dz)\eta_u(dv)\\
&\quad-\kappa\int_Q\int_{\mathbb R^d}\left(K(x-z)-K(y-z)\right)\nabla V(z)\cdot(x-y)\mu_v(dz)\eta_u(dv).
\end{align*}
By \eqref{eq:sec5-dissipativity}, the first term is bounded above by $-\frac{\sigma^2}{2}m|x-y|^2$. The remaining two terms are bounded by
$$
\kappa\|\eta\|\left(\|D^2K\|_\infty+\|\nabla K\|_\infty\sup_{v\in Q}\int_{\mathbb R^d}|\nabla V(z)|\mu_v(dz)\right)|x-y|^2.
$$
Since $\boldsymbol\mu\in \mathscr P_V(Q)$ and
$|\nabla V(z)|\le C(1+V(z))$ under Assumption~\ref{ass:basic}(iv),
$M_{\nabla V}(\boldsymbol\mu)<\infty$. Hence
\begin{align*}
\left(b_u[\boldsymbol{\mu}](x)-b_u[\boldsymbol{\mu}](y)\right)\cdot(x-y)
&\le-\Bigl[\frac{\sigma^2}{2}m-\kappa \|\eta\|\bigl(\|D^2K\|_\infty
+\|\nabla K\|_\infty M_{\nabla V}(\boldsymbol\mu)\bigr)\Bigr]|x-y|^2\\
&=-\gamma_{\boldsymbol\mu}|x-y|^2.
\end{align*}
This proves \eqref{eq:sec5-drift-dissipative}.
\end{proof}
\begin{proof}[\textbf{Proof of Theorem \ref{sec3-thm-wellposedness}}]
We use a decoupled fixed-point construction at the level of deterministic measure paths.

\medskip
\noindent\textbf{Step 1. Preliminary bounds.}
The strong monotonicity Assumption~\ref{ass:basic}(iii) implies
\begin{equation}\label{eq:sec3-coercive-xV}
x\cdot\nabla V(x)\ge \frac m2|x|^2-C
\end{equation}
and the quadratic lower bound $V(x)\ge c|x|^2-C$. Applying Assumption~\ref{ass:basic}(iv) to $G(x):=\sqrt{1+V(x)}$ gives $|\nabla G|\le C$; hence $G(x)\le G(0)+C|x|$ and $V(x)\le C(1+|x|^2)$. Therefore
\begin{equation}\label{eq:sec3-V-quadratic}
c(1+|x|^2)\le 1+V(x)\le C(1+|x|^2), \qquad |\nabla V(x)|\le C(1+|x|).
\end{equation}

Set $\Phi_x(y):=\nabla K(x-y)+K(x-y)\nabla V(y)$. Boundedness of $K$, $\nabla K$, and $D^2K$, together with the growth bounds on $\nabla V$ and $\nabla^2V$, gives
\[
\sup_{x,y\in\mathbb R^d}
\frac{|\Phi_x(y)|}{1+V(y)}<\infty,
\]
and, for $y\ne z$, $|\Phi_x(y)-\Phi_x(z)|\le C|y-z|\bigl(1+V(y)+V(z)\bigr)$. Hence,
\begin{equation}\label{eq:sec3-Phi-BLV-bound}
\sup_{x\in\mathbb R^d}\|\Phi_x\|_{BL_V}\le C_\Phi,
\end{equation}
where the $BL_V$ norm is applied componentwise. Moreover, by \eqref{eq:sec3-V-quadratic},
\begin{equation}\label{eq:sec3-Phi-linear-growth}
|\Phi_x(y)|\le C(1+|y|), \qquad x,y\in\mathbb R^d.
\end{equation}
Consequently, if a deterministic family $\boldsymbol\mu=(\mu_u)_{u\in Q}$ satisfies
$\sup_u\int|y|^2\mu_u(dy)\le M$, then its interaction force
\[
F_u[\boldsymbol\mu](x) :=-\kappa\int_Q\int_{\mathbb R^d}\Phi_x(y)\,\mu_v(dy)\eta_u(dv)
\]
satisfies
\begin{equation}\label{eq:sec3-force-growth}
\sup_{u\in Q}\sup_{x\in\mathbb R^d}|F_u[\boldsymbol\mu](x)|
\le C\kappa\|\eta\|(1+\sqrt M).
\end{equation}
Moreover,
\begin{equation}\label{eq:sec3-force-measure-Lip}
\sup_{u\in Q}\sup_{x\in\mathbb R^d}|F_u[\boldsymbol\mu](x)-F_u[\boldsymbol\nu](x)|
\le C_\Phi\kappa\|\eta\|
\sup_{v\in Q}\|\mu_v-\nu_v\|_{BL_V^*}.
\end{equation}
Finally, on every fixed moment ball, the frozen drift is uniformly one-sided Lipschitz in the spatial variable. Indeed, Lemma~\ref{lem:sec2-drift-estimates} gives
\begin{equation}\label{eq:sec3-one-sided-Lip}
\bigl(b_u[\boldsymbol\mu](x)-b_u[\boldsymbol\mu](y)\bigr)\cdot(x-y)
\le L_M|x-y|^2,
\end{equation}
where $L_M>0$.

\medskip
\noindent\textbf{Step 2. Decoupled Picard iteration.}
Set $\mu_{u,t}^{(0)}:=\bar\mu_{u,0},~ t\ge0.$
Suppose that the deterministic family $\boldsymbol\mu^{(n)}$ has been defined.  For every $u\in Q$ and every $x\in\mathbb R^d$, let $X^{(n+1)}(t,x,u)$ solve
\begin{equation}\label{eq:sec3-Picard-SDE}
\begin{cases}
 dX^{(n+1)}(t,x,u)
 =b_u[\boldsymbol\mu_t^{(n)}]\bigl(X^{(n+1)}(t,x,u)\bigr)\,dt+\sigma\,dB(t),\\
 X^{(n+1)}(0,x,u)=x,
\end{cases}
\end{equation}
and define
\begin{equation}\label{eq:sec3-Picard-law}
\mu_{u,t}^{(n+1)}
:=\mathbb E\bigl[X^{(n+1)}(t,\cdot,u)_{\#}\bar\mu_{u,0}\bigr].
\end{equation}
For a prescribed deterministic measure path, \eqref{eq:sec3-force-growth}, \eqref{eq:sec3-one-sided-Lip}, and the linear growth in \eqref{eq:sec3-V-quadratic} imply the standard global existence and pathwise uniqueness for \eqref{eq:sec3-Picard-SDE}.  The measurability of the coefficients and standard measurable dependence on parameters yield a jointly measurable version of the solution. Set
\[
R_n(t):=\sup_{u\in Q}
\int_{\mathbb R^d}|z|^2\,\mu_{u,t}^{(n)}(dz).
\]
To justify the moment recursion, localize at $\tau_R:=\inf\{t:|X^{(n+1)}(t,x,u)|\ge R\}$. It\^o's formula, \eqref{eq:sec3-coercive-xV}, \eqref{eq:sec3-force-growth}, and $2|z||F|\le \frac{\sigma^2m}{4}|z|^2+C|F|^2$ give
\[
\mathbb E|X^{(n+1)}_{t\wedge\tau_R}|^2
\le |x|^2+\mathbb E\int_0^{t\wedge\tau_R}
\left[-\frac{\sigma^2m}{4}|X^{(n+1)}_s|^2+C\bigl(1+R_n(s)\bigr)\right]ds.
\]
Integrating in $x$, dropping the nonpositive term, and then letting $R\to\infty$ by Fatou's lemma yields
\begin{equation}\label{eq:sec3-Picard-moment-recursion}
R_{n+1}(t)
\le R_0+C\int_0^t\bigl(1+R_n(s)\bigr)\,ds.
\end{equation}
For $N\ge0$, let $R_N^*(t):=\max_{0\le n\le N}R_n(t)$.  Then
\[
R_N^*(t)\le R_0+C\int_0^t\bigl(1+R_N^*(s)\bigr)\,ds,
\]
with a constant independent of $N$. For $T>0$, Gr\"{o}nwall's inequality gives,
\begin{equation}\label{eq:sec3-Picard-uniform-moment}
\sup_{n\ge0}\sup_{0\le t\le T}R_n(t)\le R_T<\infty.
\end{equation}
By \eqref{eq:sec3-V-quadratic}, the same bound holds for the $V$-moments.

Define
\[
D_n(t):=\sup_{u\in Q}
\|\mu_{u,t}^{(n)}-\mu_{u,t}^{(n-1)}\|_{BL_V^*},
\qquad n\ge1.
\]
Driving $X^{(n+1)}$ and $X^{(n)}$ by the same Brownian motion,
\eqref{eq:sec3-one-sided-Lip} together with \eqref{eq:sec3-force-measure-Lip} and Gr\"{o}nwall's inequality, we obtain
\begin{equation}\label{eq:sec3-Picard-path-difference}
\sup_{u\in Q}\sup_{x\in\mathbb R^d}
\bigl|X^{(n+1)}(t,x,u)-X^{(n)}(t,x,u)\bigr|
\le C_T\int_0^tD_n(s)\,ds,
\qquad 0\le t\le T.
\end{equation}
For $\|\varphi\|_{BL_V}\le1$,
\[
|\varphi(z)-\varphi(\widetilde z)|
\le |z-\widetilde z|\bigl(1+V(z)+V(\widetilde z)\bigr).
\]
Using \eqref{eq:sec3-Picard-path-difference}, \eqref{eq:sec3-Picard-law}, and the uniform $V$-moment bound therefore gives
\begin{equation}\label{eq:sec3-Picard-law-difference}
D_{n+1}(t)\le C_T\int_0^tD_n(s)\,ds.
\end{equation}
Since $\sup_{t\in[0,T]}D_1(t)<\infty$ by the uniform $V$-moment bound, iterating \eqref{eq:sec3-Picard-law-difference} yields
\begin{equation}\label{eq:sec3-Picard-factorial}
D_{n+1}(t)
\le C_T\frac{(C_Tt)^n}{n!},
\qquad 0\le t\le T.
\end{equation}
Thus $\boldsymbol\mu^{(n)}$ is uniformly Cauchy on every finite time interval. In addition, summing \eqref{eq:sec3-Picard-path-difference} and using \eqref{eq:sec3-Picard-factorial} shows that $X^{(n)}$ converges uniformly in $(t,x,u)$ to an adapted stochastic field $X$ on $[0,T]$.

To verify that $X\in\mathcal X_T$, let $Y^x$ solve
\[
dY_t^x=-\frac{\sigma^2}{2}\nabla V(Y_t^x)\,dt+\sigma\,dB_t, \qquad Y_0^x=x.
\]
By Assumption~\ref{ass:basic}(iii), $|Y_t^x-Y_t^0|\le e^{-\sigma^2mt/2}|x|$. Combining this with \eqref{eq:sec3-Picard-uniform-moment}, we obtain
\[
\sup_{n\ge1}\sup_{u\in Q} |X^{(n)}(t,x,u)-Y_t^x|\le C_T, \qquad 0\le t\le T.
\]
Consequently,
\[
\sup_{n\ge1}\sup_{0\le t\le T} \sup_{u\in Q} d_{\mathcal S}\bigl(X^{(n)}(t,\cdot,u),\operatorname{Id}\bigr) \le C_T\left(1+\sup_{0\le t\le T}|Y_t^0|\right),
\]
and the right-hand side has finite second moment.  Passing to the limit proves $X\in\mathcal X_T$.

Thus,
\[
\sup_{0\le t\le T}\sup_{u\in Q}
\|\mu_{u,t}^{(n)}-\bar\mu_{u,t}\|_{BL_V^*}\to 0,
\qquad
\bar\mu_{u,t}:=\mathfrak m[X]_{u,t}.
\]
Passing to the limit in \eqref{eq:sec3-Picard-SDE} by \eqref{eq:sec3-force-measure-Lip} shows that $X$ satisfies \eqref{sec3-cauthy}.  Since $T>0$ was arbitrary, the construction is global.

\medskip
\noindent\textbf{Step 3. Uniqueness and  global $V$-moment estimate.}
Let $X$ and $\widetilde X$ be two law-consistent flows with the same initial family, and write $\boldsymbol\mu=\mathfrak m[X]$ and $\boldsymbol\nu=\mathfrak m[\widetilde X]$.  On every finite interval $[0,T]$, their $V$-moments are bounded.  Driving the two systems by the same auxiliary Brownian motion and repeating \eqref{eq:sec3-Picard-path-difference}--\eqref{eq:sec3-Picard-law-difference} gives
\[
D(t):=\sup_{u\in Q}\|\mu_{u,t}-\nu_{u,t}\|_{BL_V^*}\le C_T\int_0^tD(s)\,ds.
\]
Gr\"{o}nwall's inequality yields $D\equiv0$.  With the measure paths fixed and equal, pathwise uniqueness for the frozen SDE driven by the chosen auxiliary Brownian motion gives $X(\cdot,\cdot,u)=\widetilde X(\cdot,\cdot,u)$ almost surely for each fixed $u\in Q$.

Let $R(t):=\sup_{u\in Q} \int|x|^2\,\bar\mu_{u,t}(dx).$
By \eqref{eq:sec3-force-growth} and \eqref{eq:sec3-coercive-xV}, the same It\^o estimate as above gives the integral inequality
\[
R(t)\le R(0)+C\int_0^t\bigl(1+R(s)\bigr)\,ds.
\]
Hence $R(t)\le C e^{Ct}(1+R(0))$.  The comparison \eqref{eq:sec3-V-quadratic} and $M_{V,0}\ge1$ imply \eqref{eq:PV-priori}.
\end{proof}

\begin{proof}[\textbf{Proof of Theorem \ref{sec3-thm-weak-solution}}]
Let $X$ be the flow constructed in Theorem~\ref{sec3-thm-wellposedness} and let
$\bar\mu_{u,t}=\mathfrak m[X]_{u,t}$.  For $\varphi\in C_c^2(\mathbb R^d)$, It\^o's formula gives,
\begin{align*}
\varphi(X(t,x,u)) ={}&\varphi(x)+\int_0^t\Bigl[\frac{\sigma^2}{2}\Delta\varphi(X(s,x,u))+b_u[\boldsymbol{\bar\mu}_s](X(s,x,u))\cdot\nabla\varphi(X(s,x,u))\Bigr]ds\\
&+\sigma\int_0^t\nabla\varphi(X(s,x,u))\cdot dB_s.
\end{align*}
Integrating with respect to $\bar\mu_{u,0}(dx)$ and taking expectation removes the martingale term and yields
\begin{equation}\label{eq:sec3-weak-parametrized}
\langle\varphi,\bar\mu_{u,t}\rangle=\langle\varphi,\bar\mu_{u,0}\rangle+\int_0^t\left\langle \frac{\sigma^2}{2}\Delta\varphi+b_u[\boldsymbol{\bar\mu}_s]\cdot\nabla\varphi, \bar\mu_{u,s} \right\rangle ds.
\end{equation}
This is precisely the weak formulation of \eqref{eq:parametrized-FP}, and weak continuity follows from the continuous characteristic paths.

Let $\boldsymbol\nu=(\nu_{u,t})_{u\in Q}$ be another weak solution and fix $T>0$. For fixed $u$, set $\beta_u(t,x):=b_u[\boldsymbol\nu_t](x)$. Then $\beta_u$ is Borel measurable, and the uniform $V$-moment bound together with \eqref{eq:sec3-V-quadratic} gives,
\[
|\beta_u(t,x)|\le C_T(1+|x|),\qquad
\int_0^T\!\int_{\mathbb R^d}(1+|\beta_u(t,x)|)\,\nu_{u,t}(dx)dt<\infty.
\]
Hence the superposition principle \cite[Theorem~2.5]{Trevisan2016} yields a martingale solution of $dZ_t=\beta_u(t,Z_t)dt+\sigma\,dW_t$ with marginals $\nu_{u,t}$. Moreover,
\[
|F_u[\boldsymbol\nu_t](x)-F_u[\boldsymbol\nu_t](y)|
\le \kappa\|\eta\|\left(\|D^2K\|_\infty+\|\nabla K\|_\infty
\sup_{v\in Q}\int_{\mathbb R^d}|\nabla V|\,d\nu_{v,t}\right)|x-y|
\le C_T|x-y|.
\]
By uniqueness in law for the frozen SDE, $\boldsymbol\nu$ is a fixed point of the same deterministic law map. Setting
\[
D(t):=\sup_{0\le r\le t}\sup_{u\in Q}
\|\nu_{u,r}-\bar\mu_{u,r}\|_{BL_V^*},
\]
the synchronous estimate from Step~3 gives $D(t)\le C_T\int_0^tD(s)ds$. Gr\"{o}nwall's inequality proves $D\equiv0$, and uniqueness follows since $T$ is arbitrary.

Finally, integrating \eqref{eq:sec3-weak-parametrized} over $u\in Q$ gives \eqref{sec1-eq1.03}. Estimate \eqref{eq:PV-priori} has already been proved in Theorem~\ref{sec3-thm-wellposedness}.
\end{proof}

\begin{proof}[\textbf{Proof of Corollary \ref{corollary-eq:apriori-expected-V}}]
Let $W_p(x)=(1+|x|^2)^{p/2}$ and $\tau_R:=\inf\{t:|X_t|\ge R\}$. The bounds $|\nabla W_p|\le C_p(1+|x|^{p-1})$, $|\Delta W_p|\le C_pW_p$, \eqref{eq:sec3-coercive-xV}, \eqref{eq:sec3-force-growth}, and Young's inequality give,
\[
\sup_{u\in Q}\int_{\mathbb R^d}\mathbb E W_p(X_{t\wedge\tau_R}^{x,u})\,\bar\mu_{u,0}(dx)
\le C_p(1+M_{p,0})+C_p\int_0^t\left[
\sup_{u\in Q}\int_{\mathbb R^d}\mathbb E W_p(X_{s\wedge\tau_R}^{x,u})\,\bar\mu_{u,0}(dx)+e^{C_ps}\right]ds.
\]
Gr\"{o}nwall's inequality, followed by $R\to\infty$ and Fatou's lemma, proves \eqref{eq:apriori-expected-p}.
\end{proof}

\begin{proof}[\textbf{Proof of Theorem \ref{thm:digraph_stability}}]
For $t>0$, write
\[
h_{u,t}:=\nabla\bar\mu_{u,t}+\bar\mu_{u,t}\nabla V, \qquad \mathcal I_u(t):=\int_{\mathbb R^d}\frac{|h_{u,t}(x)|^2}{\bar\mu_{u,t}(x)}\,dx.
\]
We first assume that the initial densities are smooth and strictly positive. Testing the relative-density equation with a spatial cutoff and the derivative of a convex entropy truncation, and applying Young's inequality to the bounded interaction force on $[0,T]$, gives
\[
\mathcal E(t)+\frac{\sigma^2}{4}\int_0^t\int_Q\mathcal I_u(s)\,du\,ds
\le \mathcal E(0)+C_Tt,\qquad 0\le t\le T.
\]
Integration by parts in $y$ gives, for almost every $(v,t)$,
\begin{align}\label{eq:entropy-Stein-ibp}
&\int_{\mathbb R^d}\Bigl(\nabla K(x-y)+K(x-y)\nabla V(y)\Bigr)\bar\mu_{v,t}(y)\,dy\notag\\
&\qquad=\int_{\mathbb R^d}K(x-y)\Bigl(\nabla\bar\mu_{v,t}(y)+\bar\mu_{v,t}(y)\nabla V(y)\Bigr)\,dy
=\int_{\mathbb R^d}K(x-y)h_{v,t}(y)\,dy.
\end{align}
Indeed, $\nabla_yK(x-y)=-\nabla K(x-y)$, so the first equality follows from the cutoff identity $\int\nabla_y(K(x-y)\bar\mu_{v,t}(y))\,dy=0$. Differentiating \eqref{eq:global-entropy-functional}, using mass conservation, \eqref{eq:entropy-Stein-ibp}, and integrating by parts, gives
\begin{equation}\label{eq:entropy-dissipation-refined}
\frac{d}{dt}\mathcal E(t)
=-\frac{\sigma^2}{2}\int_Q\mathcal I_u(t)\,du+I(t),
\end{equation}
where
\[
I(t)=-\kappa\int_Q\int_Q\iint_{\mathbb R^d\times\mathbb R^d}
h_{u,t}(x)\cdot K(x-y)h_{v,t}(y)\,dx\,dy\,\eta_u(dv)\,du.
\]
Set $f_t(u):=\sqrt{\mathcal I_u(t)}$. Since $\bar\mu_{u,t}$ has unit mass,
\[
\int_{\mathbb R^d}|h_{u,t}(x)|\,dx
\le
\left(\int\frac{|h_{u,t}|^2}{\bar\mu_{u,t}}\right)^{1/2}
\left(\int\bar\mu_{u,t}\right)^{1/2}
=f_t(u).
\]
Thus, for almost every $t>0$, $f_t\in L^2(Q)$.  By Lemma~\ref{lem:eta-L2-operator}, the fiber integral $\mathcal T_\eta f_t$ is well defined as an $L^2(Q)$ function and satisfies \eqref{eq:eta-L2-operator}. Consequently,
\begin{align*}
|I(t)|
&\le \kappa\|K\|_\infty\int_Q f_t(u)(\mathcal T_\eta f_t)(u)\,du\\
&\le \kappa\|K\|_\infty C_{\eta,2}\|f_t\|_{L^2(Q)}^2
=\kappa\|K\|_\infty C_{\eta,2}\int_Q\mathcal I_u(t)\,du.
\end{align*}
Combining this with \eqref{eq:entropy-dissipation-refined},
\[
\mathcal E'(t)
\le-\bigl(\frac{\sigma^2}{2}-\kappa\|K\|_\infty C_{\eta,2}\bigr)
\int_Q\mathcal I_u(t)\,du.
\]
The logarithmic Sobolev inequality yields, for almost every $u$,
\[
\mathcal I_u(t)\ge2\lambda_{LSI}\mathrm{KL}(\bar\mu_{u,t}\|\mu_\infty).
\]
Hence $\mathcal E'(t)\le-\alpha\mathcal E(t)$, and Gr\"{o}nwall's inequality proves \eqref{eq:global-decay} for smooth strictly positive initial densities.

We now remove the smoothness assumption. Let $\gamma_\varepsilon$ be the centered Gaussian density with covariance $2\varepsilon I_d$, set
\[
\bar\mu^\varepsilon_{u,0}:=\bar\mu_{u,0}*\gamma_\varepsilon,
\]
and denote by $\bar\mu^\varepsilon_{u,t}$ the corresponding solution and by $\mathcal E^\varepsilon(t)$ its global relative entropy. By the nondegeneracy of the additive noise, $\bar\mu^\varepsilon_{u,t}$ admits a density for every $t>0$; see \cite{Wang2018Landau,Crisan2018} for related regularity results.
The family $u\mapsto\bar\mu^\varepsilon_{u,0}$ is measurable, consists of smooth strictly positive densities, and has a $V$-moment bound uniform for $0<\varepsilon\le1$. We next prove that
\begin{equation}\label{eq:entropy-initial-recovery}
\lim_{\varepsilon\downarrow0}\mathcal E^{\varepsilon}(0)=\mathcal E(0).
\end{equation}

Write $\rho_{u,0}$ for the Lebesgue density of $\bar\mu_{u,0}$ and $\rho_{u,0}^{\varepsilon}=\rho_{u,0}*\gamma_\varepsilon$. Convexity of $r\mapsto r\log r$ and Jensen's inequality give
\[\int_Q\int_{\mathbb R^d}\rho_{u,0}^{\varepsilon}\log\rho_{u,0}^{\varepsilon}\,dx\,du
\le\int_Q\int_{\mathbb R^d}\rho_{u,0}\log\rho_{u,0}\,dx\,du.\]
Moreover, by \eqref{eq:sec3-V-quadratic} and the uniform initial second-moment bound, has a uniformly bounded second moment, we obtain
\[\int_Q\int_{\mathbb R^d}V(x)\,\bar\mu_{u,0}^{\varepsilon}(dx)\,du
\longrightarrow\int_Q\int_{\mathbb R^d}V(x)\,\bar\mu_{u,0}(dx)\,du.\]
These two facts give $\limsup_{\varepsilon\downarrow0}\mathcal E^{\varepsilon}(0)\le\mathcal E(0)$. Conversely, with $M_0^{\varepsilon}(du,dx):=du\,\bar\mu_{u,0}^{\varepsilon}(dx)$ and $M_0(du,dx):=du\,\bar\mu_{u,0}(dx)$, one has $M_0^{\varepsilon}\rightharpoonup M_0$ and
\[\mathcal E^{\varepsilon}(0)=\mathrm{KL}\bigl(M_0^{\varepsilon}\,\|\,du\otimes\mu_\infty\bigr),
\qquad\mathcal E(0)=\mathrm{KL}\bigl(M_0\,\|\,du\otimes\mu_\infty\bigr).\]
Lower semicontinuity of relative entropy therefore gives the reverse $\liminf$ inequality and proves \eqref{eq:entropy-initial-recovery}.

We next establish convergence of the corresponding solutions. Couple the initial variables by $X_{u,0}^{\varepsilon}=X_{u,0}+\sqrt{2\varepsilon}\,Z$, with $Z$ a standard Gaussian independent of $X_{u,0}$, and drive the two nonlinear characteristics by the same Brownian motion. Set
\[D_\varepsilon(t):=\sup_{u\in Q}\|\bar\mu_{u,t}^{\varepsilon}-\bar\mu_{u,t}\|_{BL_V^*},\qquad
\Delta_{u,t}:=X_{u,t}^{\varepsilon}-X_{u,t}.\]
On a fixed interval $[0,T]$, the moment bounds for the two solutions are uniform in $0<\varepsilon\le1$. Thus, \eqref{eq:sec3-one-sided-Lip} and \eqref{eq:sec3-force-measure-Lip} yield
\begin{equation}\label{eq:entropy-approx-path}
|\Delta_{u,t}|\le C_T\left(|\Delta_{u,0}|+\int_0^tD_\varepsilon(s)\,ds\right),
\qquad 0\le t\le T.
\end{equation}
Moreover, conditioning on the initial values yields
\begin{equation}\label{eq:entropy-approx-conditional-moment}
\mathbb E\!\left[1+V(X_{u,t}^{\varepsilon})+V(X_{u,t})
\,\middle|\,X_{u,0}^{\varepsilon},X_{u,0}\right]
\le C_T\bigl(1+V(X_{u,0}^{\varepsilon})+V(X_{u,0})\bigr).
\end{equation}
For $\|\varphi\|_{BL_V}\le1$, combine \eqref{eq:entropy-approx-path}--\eqref{eq:entropy-approx-conditional-moment} with
\[|\varphi(X_{u,t}^{\varepsilon})-\varphi(X_{u,t})|
\le |\Delta_{u,t}|\bigl(1+V(X_{u,t}^{\varepsilon})+V(X_{u,t})\bigr).\]
Since $1+V(x)\asymp1+|x|^2$ and $X_{u,0}^{\varepsilon}=X_{u,0}+\sqrt{2\varepsilon}Z$, independence of $Z$ and the uniform second-moment bound imply
\[\sup_{u\in Q}\mathbb E\!\left[|\Delta_{u,0}|\bigl(1+V(X_{u,0}^{\varepsilon})+V(X_{u,0})\bigr)\right]\le C\sqrt\varepsilon.\]
Taking expectations and then the supremum over $u$ yields
\begin{equation}\label{eq:entropy-approx-stability}
D_\varepsilon(t)\le C_T\sqrt\varepsilon+C_T\int_0^tD_\varepsilon(s)\,ds,
\qquad 0\le t\le T.
\end{equation}
Gr\"{o}nwall's inequality applied to \eqref{eq:entropy-approx-stability} yields $\sup_{0\le t\le T}D_\varepsilon(t)\to0$. Thus, $\bar\mu_{u,t}^{\varepsilon}\rightharpoonup\bar\mu_{u,t}$. Lower semicontinuity of relative entropy and Fatou's lemma imply
\[\mathcal E(t)\le\liminf_{\varepsilon\downarrow0}\mathcal E^{\varepsilon}(t).\]
Applying the already proved smooth estimate to $\mathcal E^{\varepsilon}$ and using \eqref{eq:entropy-initial-recovery}, we conclude that
\[\mathcal E(t)\le\liminf_{\varepsilon\downarrow0}e^{-\alpha t}\mathcal E^{\varepsilon}(0)
=e^{-\alpha t}\mathcal E(0),\]
which proves \eqref{eq:global-decay} for the stated finite-entropy initial value.

Finally, Pinsker's inequality followed by Cauchy--Schwarz inequality on $Q=[0,1]$ gives
\begin{align*}
\int_Q\|\bar\mu_{u,t}-\mu_\infty\|_{TV}\,du
\le \int_Q\sqrt{2\,\mathrm{KL}(\bar\mu_{u,t}\|\mu_\infty)}\,du\le\left(2\int_Q\mathrm{KL}(\bar\mu_{u,t}\|\mu_\infty)\,du\right)^{1/2},
\end{align*}
and \eqref{eq:entropy-TV-decay} follows from \eqref{eq:global-decay}.
\end{proof}

\begin{proof}[\textbf{Proof of Lemma \ref{lem:sec5-Phi-BLV}}]
By Assumption \ref{ass:basic}, there exists a constant $C>0$ such that
\begin{equation}\label{eq:sec5-growth-grad-Hess}
|\nabla V(y)|\le C(1+V(y)),
\end{equation}
and, for all $y,z\in\mathbb R^d$,
\begin{equation}\label{eq:sec5-growth-Hess-segment}
\sup_{\theta\in[0,1]}|\nabla^2V(\theta y+(1-\theta)z)|\le C(1+V(y)+V(z)).
\end{equation}

We first estimate the weighted supremum norm. Since $K\in W^{2,\infty}(\mathbb R^d)$, both $K$ and $\nabla K$ are bounded. Hence, using \eqref{eq:sec5-growth-grad-Hess},
\begin{align*}
\frac{|\Phi_x(y)|}{1+V(y)}
\le \frac{|\nabla K(x-y)|}{1+V(y)}+\frac{|K(x-y)||\nabla V(y)|}{1+V(y)} \le \|\nabla K\|_\infty+\|K\|_\infty C.
\end{align*}
Therefore,
\begin{equation}\label{eq:sec5-Phi-sup}
\sup_{y\in\mathbb R^d}\frac{|\Phi_x(y)|}{1+V(y)}\le C.
\end{equation}
Next we estimate the weighted Lipschitz seminorm. For $y\neq z$,
\begin{align*}
|\Phi_x(y)-\Phi_x(z)|
&\le |\nabla K(x-y)-\nabla K(x-z)| \\
&\quad + |K(x-y)|\,|\nabla V(y)-\nabla V(z)| \\
&\quad + |K(x-y)-K(x-z)|\,|\nabla V(z)|.
\end{align*}
By the mean value theorem, \eqref{eq:sec5-growth-grad-Hess} and \eqref{eq:sec5-growth-Hess-segment},
\begin{align*}
|\Phi_x(y)-\Phi_x(z)|
&\le \|D^2K\|_\infty |y-z|  + \|K\|_\infty |y-z|\sup_{\theta\in[0,1]}|\nabla^2V(\theta y+(1-\theta)z)| \\
&\quad + \|\nabla K\|_\infty |y-z|\,|\nabla V(z)| \\
&\le C|y-z|(1+V(y)+V(z)).
\end{align*}
Consequently,
\begin{equation}\label{eq:sec5-Phi-Lip}
\sup_{y\neq z}\frac{|\Phi_x(y)-\Phi_x(z)|}{|y-z|(1+V(y)+V(z))}\le C.
\end{equation}
Combining \eqref{eq:sec5-Phi-sup} and \eqref{eq:sec5-Phi-Lip}, we obtain \eqref{eq:sec5-Phi-BLV}. The proof is complete.
\end{proof}

\begin{proof}[\textbf{Proof of Lemma \ref{lem:sec5-drift-estimates}}]
For the measure dependence, by \eqref{eq:sec5-drift},
\begin{align*}
b_u[\boldsymbol{\mu}](x)-b_u[\boldsymbol{\nu}](x)
&=-\kappa\int_Q\int_{\mathbb R^d}\left(\nabla K(x-y)+K(x-y)\nabla V(y)\right)(\mu_v-\nu_v)(dy)\eta_u(dv).
\end{align*}
Hence, by the dual definition of $\|\cdot\|_{BL_V^*}$ and Lemma \ref{lem:sec5-Phi-BLV},
$$
\left|\int_{\mathbb R^d}\Phi_x(y)(\mu_v-\nu_v)(dy)\right|
\le C_D\|\mu_v-\nu_v\|_{BL_V^*}.
$$
Therefore,
\begin{align*}
|b_u[\boldsymbol{\mu}](x)-b_u[\boldsymbol{\nu}](x)|
&\le \kappa\int_Q\left|\int_{\mathbb R^d}\Phi_x(y)(\mu_v-\nu_v)(dy)\right||\eta_u|(dv) \\
&\le C_D\kappa\int_Q\|\mu_v-\nu_v\|_{BL_V^*}|\eta_u|(dv) \\
&\le C_D\kappa\|\eta\|\sup_{u\in Q}\|\mu_u-\nu_u\|_{BL_V^*}.
\end{align*}
This completes the proof.
\end{proof}

\begin{proof}[\textbf{Proof of Lemma \ref{lem:sec5-lyapunov}}]
Assumption~\ref{ass:basic}(iii) with $y=0$ gives $(\nabla V(x)-\nabla V(0))\cdot x\ge m|x|^2$,
and using Young's inequality,
\begin{equation}\label{eq:x-gradV-coercive}
x\cdot\nabla V(x)\ge \frac m2|x|^2-C_0.
\end{equation}
Moreover,
\begin{equation}\label{eq:V-lower-refined}
V(x)\ge c_1|x|^2-C_1.
\end{equation}
On the other hand, Assumption~\ref{ass:basic}(iv) gives
$|\nabla V(x)|\le C_V^{1/2}(1+V(x))^{1/2}$. Integrating this differential inequality along the segment $r\mapsto rx$ yields
\begin{equation}\label{eq:V-quadratic-comparison-refined}
1+V(x)\asymp1+|x|^2.
\end{equation}

Let $F_u[\boldsymbol\mu](x):=-\kappa\int_Q\int_{\mathbb R^d}\Phi_x(y)\,\mu_v(dy)\eta_u(dv).$
Since $K$ and $\nabla K$ are bounded and $|\nabla V(y)|^2\le C_V(1+V(y))\le C(1+|y|^2)$, we have $|\Phi_x(y)|\le C(1+|y|)$.
Writing
\[M_2(t):=\sup_{u\in Q}\int_{\mathbb R^d}|x|^2\bar\mu_{u,t}(dx),\]
we therefore have
\begin{equation}\label{eq:mean-field-force-second-moment}
\sup_{u,x}|F_u[\bar{\boldsymbol\mu}_t](x)|
\le C\kappa\bigl(1+\sqrt{M_2(t)}\bigr).
\end{equation}
Applying It\^o's formula to $|\bar X_u(t)|^2$ and using \eqref{eq:x-gradV-coercive},
\begin{align*}
\frac{d}{dt}\mathbb E|\bar X_u(t)|^2
&\le -\frac{\sigma^2}{2}m\mathbb E|\bar X_u(t)|^2+C
+2\mathbb E\bigl[|\bar X_u(t)|\,|F_u[\bar{\boldsymbol\mu}_t](\bar X_u(t))|\bigr].
\end{align*}
By \eqref{eq:mean-field-force-second-moment} and Young's inequality,
\[2|x|\,C\kappa(1+\sqrt{M_2(t)})\le \frac{\sigma^2m}{4}|x|^2+C\kappa^2(1+M_2(t)).\]
For each fixed $u$,
\[\frac{d}{dt}\mathbb E|\bar X_u(t)|^2\le-a\,\mathbb E|\bar X_u(t)|^2+C\bigl(1+\kappa^2M_2(t)\bigr),\]
with $a:=\sigma^2m/4$. Variation of constants and then the supremum over $u$ give
\begin{equation}\label{eq:mean-field-second-moment-volterra}
M_2(t)\le e^{-at}M_2(0)+C\int_0^te^{-a(t-s)}\bigl(1+\kappa^2M_2(s)\bigr)\,ds.
\end{equation}
Hence, if $M_2^*(t):=\sup_{0\le s\le t}M_2(s)$,
\[M_2^*(t)\le M_2(0)+\frac Ca+\frac{C\kappa^2}{a}M_2^*(t).\]
Choose $\kappa_L(M_0)>0$ so that $C\kappa_L^2/a<1/2$.  Then $\sup_{t\ge0}M_2(t)<\infty$, and the two-sided comparison \eqref{eq:V-quadratic-comparison-refined} yields \eqref{eq:sec5-uniform-moment} with a constant $M_*=M_*(M_0)$.

The bound \eqref{eq:mean-field-force-second-moment} is now uniform in time. Along the frozen diffusion $Y_r^{s,x,u}$, It\^o's formula gives
\[\frac{d}{dr}\mathbb E|Y_r^{s,x,u}|^2\le-\frac{\sigma^2m}{4}\mathbb E|Y_r^{s,x,u}|^2+C,\]
after decreasing $\kappa_L$ if necessary. Therefore, for some $\omega_L>0$,
\[\mathbb E|Y_t^{s,x,u}|^2\le e^{-\omega_L(t-s)}|x|^2+C,\]
uniformly in $u,s,t$. The two-sided comparison \eqref{eq:V-quadratic-comparison-refined} proves \eqref{eq:sec5-lyapunov}.
\end{proof}
\begin{proof}[\textbf{Proof of Lemma \ref{lem:sec5-backward-wellposed}}]
By Assumption~\ref{ass:basic}(iv) and Lemma \ref{lem:sec5-lyapunov},
\[\sup_{r\ge0}\sup_{v\in Q}\int_{\mathbb R^d} |\nabla V(z)|\,\bar\mu_{v,r}(dz)\le \sqrt{C_VM_*}.\]
Hence,
\begin{align*}
&(b_u[\bar{\boldsymbol\mu}_r](x)-b_u[\bar{\boldsymbol\mu}_r](y))\cdot(x-y)\\
&\quad\le-\left[\frac{\sigma^2}{2}m-\kappa\|\eta\|\left(\|D^2K\|_\infty+
\|\nabla K\|_\infty\sqrt{C_VM_*}\right)\right]|x-y|^2
=-\gamma_*|x-y|^2.
\end{align*}
Thus, if $Y^{s,x,u}$ and $Y^{s,y,u}$ are driven by the same Brownian motion,
\begin{equation}\label{eq:frozen-sync-contraction}
|Y_T^{s,x,u}-Y_T^{s,y,u}|
\le e^{-\gamma_*(T-s)}|x-y|.
\end{equation}
Let $\tau=T-s$. For $\|\varphi\|_{BL_V}\le1$, the definition of the weighted Lipschitz norm, \eqref{eq:frozen-sync-contraction}, and Lemma~\ref{lem:sec5-lyapunov} give
\begin{align*}
|P_{s,T}^u\varphi(x)-P_{s,T}^u\varphi(y)|
&\le \mathbb E\Bigl[|Y_T^{s,x,u}-Y_T^{s,y,u}|
\bigl(1+V(Y_T^{s,x,u})+V(Y_T^{s,y,u})\bigr)\Bigr]\\
&\le Ce^{-\gamma_*\tau}|x-y|\bigl(1+V(x)+V(y)\bigr).
\end{align*}
Thus
\begin{equation}\label{eq:backward-weighted-lip-proof}
|P_{s,T}^u\varphi(x)-P_{s,T}^u\varphi(y)|
\le Ce^{-\gamma_*\tau}|x-y|(1+V(x)+V(y)).
\end{equation}
First, \eqref{eq:backward-weighted-lip-proof} yields
\begin{equation}\label{eq:backward-A}
\frac{|P_{s,T}^u\varphi(x)-P_{s,T}^u\varphi(0)|}{1+V(x)}\le Ce^{-\gamma_*\tau}|x|.
\end{equation}
Second, Lemma~\ref{lem:sec5-lyapunov} gives
\[|P_{s,T}^u\varphi(x)|\le C\bigl(1+e^{-\omega_L\tau}V(x)\bigr),\qquad|P_{s,T}^u\varphi(0)|\le C,\]
and hence
\begin{equation}\label{eq:backward-B}
\frac{|P_{s,T}^u\varphi(x)-P_{s,T}^u\varphi(0)|}{1+V(x)}
\le C\left(\frac1{1+V(x)}+e^{-\omega_L\tau}\right).
\end{equation}
Since $1+V(x)\ge C(1+|x|^2)$, split at $R_\tau=e^{\gamma_*\tau/3}$. On $|x|\le R_\tau$, \eqref{eq:backward-A} is bounded by $Ce^{-2\gamma_*\tau/3}$. On $|x|>R_\tau$, \eqref{eq:backward-B} is bounded by
$C(e^{-2\gamma_*\tau/3}+e^{-\omega_L\tau})$. Together with \eqref{eq:backward-weighted-lip-proof}, this proves \eqref{eq:sec5-backward-quotient} with
$\lambda_B=\min\{2\gamma_*/3,\omega_L\}$. The prefactors in these estimates depend only on $C_L$, the comparison constants in \eqref{eq:V-quadratic-comparison-refined}, and $V(0)$, so a single $C_B$ works throughout the range in the lemma.

It remains to justify the spatial regularity used below.  Fix $\varepsilon>0$ and $R<\infty$.  On $[0,T-\varepsilon]\times B_R$, the equation is uniformly elliptic and its drift is locally bounded with locally bounded spatial derivative.  Standard local parabolic $L^p$ regularity therefore gives, for every finite $p$, a representative of $P_{\cdot,T}^u\varphi$ with the local parabolic Sobolev regularity required by Krylov's generalized It\^o's formula; see, \cite{Krylov1980}.  In particular, choosing $p>d+2$ gives a spatially $C^1$ representative away from the terminal time.  Since \eqref{eq:backward-weighted-lip-proof} was obtained directly for the original $BL_V$ terminal function, divide that estimate by $|x-y|$ and let $y\to x$. This yields
\[|\nabla P_{s,T}^u\varphi(x)|\le Ce^{-\gamma_*(T-s)}(1+V(x))\|\varphi\|_{BL_V}.\]
The Lyapunov estimate controls the polynomial growth of the regularized solution, so the local regularity and the estimate extend from bounded terminal data to $\varphi\in BL_V$ by truncation.
\end{proof}
\begin{proof}[\textbf{Proof of Lemma \ref{lem:sec5-dual-representation}}]
Fix $u\in Q$ and write $\psi(s,x):=P_{s,T}^u\varphi(x)$. By Section~\ref{sec3}, there exists a diffusion $Z$ satisfying
\[dZ_s=b_u[\bar{\boldsymbol\nu}_s](Z_s)\,ds+\sigma\,dW_s,\qquad \mathscr L(Z_s)=\bar{\nu}_{u,s}.\]
Fix $\varepsilon>0$ and let $\tau_R:=\inf\{s\ge0:|Z_s|\ge R\}$. Lemma~\ref{lem:sec5-backward-wellposed} and Krylov's generalized It\^o's formula applied on $[0,T-\varepsilon]$ to the stopped process $Z_{s\wedge\tau_R}$ give
\begin{align*}
\mathbb E\psi\bigl((T-\varepsilon)\wedge\tau_R,
Z_{(T-\varepsilon)\wedge\tau_R}\bigr)-\mathbb E\psi(0,Z_0)
=\mathbb E\int_0^{(T-\varepsilon)\wedge\tau_R}\bigl(b_u[\bar{\boldsymbol\nu}_s]-b_u[\bar{\boldsymbol\mu}_s]\bigr)(Z_s)
\cdot\nabla\psi(s,Z_s)\,ds.
\end{align*}
By the $V$-moment bounds, Lemma~\ref{lem:sec5-drift-estimates}, (\ref{eq:sec5-backward-gradient}), dominated convergence allows us to let $R\to\infty$ and then $\varepsilon\downarrow0$, yielding
\begin{equation}\label{eq:dual-nu-probabilistic}
\langle\varphi,\bar{\nu}_{u,T}\rangle-\langle P_{0,T}^u\varphi,\bar{\nu}_{u,0}\rangle
=\int_0^T\left\langle\bigl(b_u[\bar{\boldsymbol\nu}_s]-b_u[\bar{\boldsymbol\mu}_s]\bigr)
\cdot\nabla P_{s,T}^u\varphi,\bar{\nu}_{u,s}\right\rangle ds.
\end{equation}
For $\bar\mu_{u,t}$, the Markov property of the same frozen semigroup gives directly
$\langle\varphi,\bar\mu_{u,T}\rangle=\langle P_{0,T}^u\varphi,\bar\mu_{u,0}\rangle.$
Subtracting \eqref{eq:dual-nu-probabilistic} from this identity yields exactly \eqref{eq:sec5-dual-representation}.
\end{proof}

\begin{proof}[\textbf{Proof of Theorem \ref{thm:sec5-macro-contractivity}}]
For $\|\varphi\|_{BL_V}\le1$, the measure $\bar\mu_{u,0}-\bar\nu_{u,0}$ has zero total mass. By \eqref{eq:BLV-quotient-duality} and \eqref{eq:sec5-backward-quotient},
\[
\left|\left\langle P_{0,T}^u\varphi,\bar\mu_{u,0}-\bar\nu_{u,0}\right\rangle\right|
\le C_Be^{-\lambda_BT}\sup_{v\in Q}\|\bar\mu_{v,0}-\bar\nu_{v,0}\|_{BL_V^*}.
\]
Lemma~\ref{lem:sec5-drift-estimates}, \ref{lem:sec5-lyapunov}, \eqref{eq:sec5-backward-gradient}, and the moment bound give
\begin{align*}
&\left|\left\langle
(b_u[\bar{\boldsymbol\mu}_s]-b_u[\bar{\boldsymbol\nu}_s])
\cdot\nabla P_{s,T}^u\varphi,\bar\nu_{u,s}
\right\rangle\right|\\
&\quad\le C_D C_B\kappa\|\eta\|e^{-\gamma_*(T-s)}
\sup_{v\in Q}\|\bar\mu_{v,s}-\bar\nu_{v,s}\|_{BL_V^*}
\int_{\mathbb R^d}(1+V(x))\,\bar\nu_{u,s}(dx)\\
&\quad\le C_D C_B\kappa\|\eta\|M_*e^{-\gamma_*(T-s)}
\sup_{v\in Q}\|\bar\mu_{v,s}-\bar\nu_{v,s}\|_{BL_V^*}.
\end{align*}
Since $\lambda_B\le\gamma_*$, the dual representation yields
\begin{equation}\label{eq:macro-volterra-refined}
\begin{aligned}
\sup_{u\in Q}\|\bar\mu_{u,T}-\bar\nu_{u,T}\|_{BL_V^*}
&\le C_Be^{-\lambda_BT}
\sup_{u\in Q}\|\bar\mu_{u,0}-\bar\nu_{u,0}\|_{BL_V^*}\\
&\quad+C_D C_B\kappa\|\eta\|M_*
\int_0^T e^{-\lambda_B(T-s)}
\sup_{u\in Q}\|\bar\mu_{u,s}-\bar\nu_{u,s}\|_{BL_V^*}\,ds.
\end{aligned}
\end{equation}
Multiplying by $e^{\lambda_BT}$ and applying Gr\"{o}nwall's inequality gives
\[
\sup_{u\in Q}\|\bar\mu_{u,T}-\bar\nu_{u,T}\|_{BL_V^*}
\le C_Be^{-\lambda T}
\sup_{u\in Q}\|\bar\mu_{u,0}-\bar\nu_{u,0}\|_{BL_V^*},
\qquad
\lambda:=\lambda_B-C_D C_B\kappa\|\eta\|M_*>0.
\]
This proves \eqref{eq:sec5-macro-contractivity}.
Finally, integration by parts gives
\[
\int_{\mathbb R^d}
\bigl[\nabla K(x-y)+K(x-y)\nabla V(y)\bigr]\mu_\infty(dy)=0.
\]
Together with $\nabla\mu_\infty=-\mu_\infty\nabla V$, this shows that the constant family $\bar\nu_{u,t}\equiv\mu_\infty$ is stationary. Taking the common moment bound to include $\int_{\mathbb R^d}(1+V)\,d\mu_\infty$ and applying the preceding estimate proves \eqref{eq:sec5-macro-equilibrium}.
\end{proof}

\begin{proof}[\textbf{Proof of Lemma \ref{lem:sec5-label-regularity}}]
We first show that $u\mapsto\bar\mu_{u,t}$ is continuous uniformly for $t\in[0,T]$. Let $\boldsymbol\mu^{(n)}$ be the Picard sequence constructed in Section~\ref{sec3} and set
\[
\omega_{n,T}(r):=
\sup_{0\le t\le T}\sup_{\substack{u,v\in Q\\ |u-v|\le r}}
\|\mu_{u,t}^{(n)}-\mu_{v,t}^{(n)}\|_{BL_V^*}.
\]
By Assumption~\ref{ass:label-regularity}, $\omega_{0,T}(r)\le L_0r$. Suppose that $\omega_{n,T}(r)\to0$ as $r\downarrow0$ and define
\[
H_t^{(n)}(x,w):=\int_{\mathbb R^d}\Phi_x(y)\mu_{w,t}^{(n)}(dy).
\]
Lemma~\ref{lem:sec5-Phi-BLV}, \eqref{eq:sec3-Picard-uniform-moment}, and \eqref{eq:sec3-V-quadratic} imply
\[
\sup_{0\le t\le T}\sup_{x,w}|H_t^{(n)}(x,w)|\le C_T,
\qquad
|H_t^{(n)}(x,w)-H_t^{(n)}(x,z)|
\le C_\Phi\omega_{n,T}(|w-z|).
\]
Define
\[
\mathcal H_{n,T}
=\{H_t^{(n)}(x,\cdot):0\le t\le T,\ x\in\mathbb R^d\},
\]
by the Arzel\`a--Ascoli theorem, $\mathcal H_{n,T}$ is relatively compact in $C(Q)$. Together this with Proposition~\ref{guanjianjiashe}, yields
\[
\alpha_{n,T}(r):=
\sup_{\substack{u,v\in Q\\ |u-v|\le r}}
\sup_{0\le t\le T}\sup_{x\in\mathbb R^d}
\left|
\int_QH_t^{(n)}(x,w)\eta_u(dw)
-\int_QH_t^{(n)}(x,w)\eta_v(dw)
\right|
\longrightarrow0
\]
as $r\downarrow0$. Consequently,
\[
\sup_{\substack{u,v\in Q\\ |u-v|\le r}}
\sup_{0\le t\le T}\sup_{x\in\mathbb R^d}
|b_u[\boldsymbol\mu_t^{(n)}](x)-b_v[\boldsymbol\mu_t^{(n)}](x)|
\le\kappa\alpha_{n,T}(r).
\]
By the finite-time moment bound and \eqref{eq:sec3-one-sided-Lip}, synchronous coupling and the weighted Lipschitz estimate yield
\[
\omega_{n+1,T}(r)
\le C_TL_0r+C_T\kappa\alpha_{n,T}(r).
\]
Thus $\omega_{n+1,T}(r)\to0$. By induction and the uniform convergence of $\boldsymbol\mu^{(n)}$ established in Section~\ref{sec3}, we obtain
\begin{equation}\label{eq:finite-horizon-label-continuity}
\lim_{r\downarrow0}
\sup_{0\le t\le T}
\sup_{\substack{u,v\in Q\\ |u-v|\le r}}
\|\bar\mu_{u,t}-\bar\mu_{v,t}\|_{BL_V^*}=0.
\end{equation}
By Theorem~\ref{thm:sec5-macro-contractivity}, the stationary distribution $\mu_\infty$ satisfies
\[
\sup_{u\in Q}\|\bar\mu_{u,t}-\mu_\infty\|_{BL_V^*}
\le Ce^{-\lambda t}
\sup_{u\in Q}\|\bar\mu_{u,0}-\mu_\infty\|_{BL_V^*}.
\]
The last supremum is finite by the uniform $V$-moment bound. Hence, for every $\varepsilon>0$, choose $T_\varepsilon$ so large that
\[
\sup_{t\ge T_\varepsilon}\sup_{u,v\in Q}
\|\bar\mu_{u,t}-\bar\mu_{v,t}\|_{BL_V^*}
\le\frac{\varepsilon}{2}.
\]
Applying \eqref{eq:finite-horizon-label-continuity} on $[0,T_\varepsilon]$, choose $r_\varepsilon>0$ such that the same difference is at most $\varepsilon/2$ whenever $|u-v|\le r_\varepsilon$. Therefore $\omega_\mu(r_\varepsilon)\le\varepsilon$, which proves \eqref{eq:sec5-label-regularity}.
\end{proof}


\begin{proof}[\textbf{Proof of Lemma \ref{lem:sec5-exp-lyapunov}}]
By Lemma~\ref{lem:sec5-lyapunov}, there exists a constant $C_F<\infty$, uniform over $0<\kappa\le\kappa_E$, such that
\[
\sup_{t\ge0}\sup_{u,x}|F_u[\bar{\boldsymbol\mu}_t](x)|\le C_F\kappa.
\]
For $F_b(x):=e^{b|x|^2}$,
\[
\nabla F_b(x)=2bxF_b(x),
\qquad
\Delta F_b(x)=(2bd+4b^2|x|^2)F_b(x).
\]
Using \eqref{eq:x-gradV-coercive}, with $D_V:=|\nabla V(0)|^2/(2m)$ as the constant in that bound,
\begin{align*}
\mathscr L_{\bar{\boldsymbol\mu}_t,u}F_b(x)
&=F_b(x)\Bigl[-\sigma^2b\,x\cdot\nabla V(x)
+2b\,x\cdot F_u[\bar{\boldsymbol\mu}_t](x)
+\sigma^2bd+2\sigma^2b^2|x|^2\Bigr]\\
&\le F_b(x)\Bigl[-\frac{\sigma^2bm}{2}|x|^2+C
+2bC_F\kappa|x|+2\sigma^2b^2|x|^2\Bigr].
\end{align*}
For $0<b\le\min\{b_0,m/16\}$, Young's inequality gives
\begin{equation}\label{eq:mf-exp-generator-refined}
\mathscr L_{\bar{\boldsymbol\mu}_t,u}F_b(x)
\le -c_b|x|^2F_b(x)+C_bF_b(x).
\end{equation}
Since the negative term dominates for large $|x|$, \eqref{eq:mf-exp-generator-refined} implies the Foster--Lyapunov inequality
\[
\mathscr L_{\bar{\boldsymbol\mu}_t,u}F_b\le-\lambda_bF_b+C_b'
\]
for suitable $\lambda_b,C_b'>0$. After localization and expectation,
\[
\sup_{t\ge0}\sup_{u\in Q}\mathbb E e^{b|\widetilde X_u(t)|^2}<\infty
\]
provided $b\le b_0$. Taking $b=a_0=\min\{b_0,m/16\}$ gives \eqref{eq:sec5-mf-gaussian}.

We next establish a uniform exponential estimate for the coupled $N$-particle and nonlinear systems. Write
\[
U_N(t):=\frac1N\sum_{i=1}^N|X_i(t)|^2,
\qquad
\widetilde U_N(t):=\frac1N\sum_{i=1}^N|\widetilde X_i(t)|^2,
\qquad
Z_N=1+U_N+\widetilde U_N.
\]
Let $\widehat A^N=(A_{ij}^N)_{i,j=1}^N$. By \eqref{eq:row-square-constant},
\begin{equation}\label{eq:A-operator-refined}
\left\|\frac{\widehat A^N}{N}\right\|_{\ell^2\to\ell^2}
\le \left\|\frac{\widehat A^N}{N}\right\|_{HS}
=\frac1N\left(\sum_{i=1}^N\sum_{j=1}^N(A_{ij}^N)^2\right)^{1/2}
\le C_A.
\end{equation}
Applying It\^o's formula to $U_N$ gives
\begin{align*}
dU_N={}&-\frac{\sigma^2}{N}\sum_{i=1}^N X_i\cdot\nabla V(X_i)\,dt
-\frac{2\kappa}{N^2}\sum_{i=1}^N\sum_{j=1}^N A_{ij}^N X_i\cdot \Phi_{X_i}(X_j)\,dt
+\sigma^2d\,dt+dM_N^X.
\end{align*}
where $M_N^X(t):=\frac{2\sigma}{N}\sum_{i=1}^N\int_0^t X_i(s)\cdot dB_i(s)$
is a continuous local martingale.
Since $|\Phi_x(y)|\le L_G(1+|y|)$, \eqref{eq:A-operator-refined} yields
\begin{align*}
\frac1{N^2}\sum_{i=1}^N\sum_{j=1}^N|A_{ij}^N|\,|X_i|(1+|X_j|)
&\le C_A
\left(\frac1N\sum_{i=1}^N|X_i|^2\right)^{1/2}
\left(\frac1N\sum_{j=1}^N(1+|X_j|)^2\right)^{1/2}\\
&\le \sqrt{2}C_A(1+U_N).
\end{align*}
For $\kappa\le\kappa_E$ we have $2\kappa L_G\sqrt{2}C_A\le \sigma^2m/4$. Combining this estimate with \eqref{eq:x-gradV-coercive} yields
\begin{equation}\label{eq:UN-drift-refined}
dU_N\le[-c_XU_N+C_X]dt+dM_N^X,
\end{equation}
where $c_X=\sigma^2m/4$ and $C_X=\sigma^2(D_V+d)+c_X$. Similarly, for the nonlinear particles, the frozen drift estimate in the proof of Lemma~\ref{lem:sec5-lyapunov} gives
\begin{equation}\label{eq:Utilde-drift-refined}
d\widetilde U_N\le[-c_{\widetilde X}\widetilde U_N+C_{\widetilde X}]dt+dM_N^{\widetilde X},
\end{equation}
Here $c_{\widetilde X}=c_X$. We may take $C_{\widetilde X}=\sigma^2(D_V+d)+(\kappa_E C_F)^2/c_X$ by Young's inequality and the uniform force bound at the start of this proof. The local martingale is
\[
M_N^{\widetilde X}(t):=\frac{2\sigma}{N}\sum_{i=1}^N
\int_0^t\widetilde X_i(s)\cdot dB_i(s).
\]
Adding \eqref{eq:UN-drift-refined} and \eqref{eq:Utilde-drift-refined}, we obtain
\begin{equation}\label{eq:ZN-drift-proof}
dZ_N\le(-c_0Z_N+C_0)dt+dM_N,
\end{equation}
where $c_0=c_X$ and $C_0=c_X+C_X+C_{\widetilde X}$, and $dM_N=\frac{2\sigma}{N}\sum_{i=1}^N(X_i+\widetilde X_i)\cdot dB_i.$ Consequently,
\begin{align}\label{eq:ZN-qv-proof}
d\langle M_N\rangle_t
&=\frac{4\sigma^2}{N^2}\sum_{i=1}^N|X_i+\widetilde X_i|^2\,dt\\
&\le\frac{8\sigma^2}{N^2}\sum_{i=1}^N
\bigl(|X_i|^2+|\widetilde X_i|^2\bigr)\,dt
\le\frac{8\sigma^2}{N}Z_N(t)\,dt.\notag
\end{align}
Applying It\^o's formula to $e^{bZ_N}$ and using \eqref{eq:ZN-drift-proof}--\eqref{eq:ZN-qv-proof}, we obtain
\[
d(e^{bZ_N})\le e^{bZ_N}\left[-bc_0Z_N+bC_0+\frac{b^2C_M}{2N}Z_N\right]dt+d\mathcal N_t,
\]
where $\mathcal N_t:=b\int_0^t e^{bZ_N(s)}\,dM_N(s)=\frac{2b\sigma}{N}\sum_{i=1}^N\int_0^te^{bZ_N(s)}\bigl(X_i(s)+\widetilde X_i(s)\bigr)\cdot dB_i(s)$ is a continuous local martingale and $C_M=8\sigma^2$.
Choose $b>0$ so that $bC_M\le c_0$. Then
\[
d(e^{bZ_N})\le e^{bZ_N}\left[-\frac{bc_0}{2}Z_N+bC_0\right]dt+d\mathcal N_t.
\]
Thus, for some $\lambda_b,C_b>0$,
\begin{equation}\label{eq:ZN-exp-Foster-refined}
\frac{d}{dt}\mathbb E e^{bZ_N(t)}
\le-\lambda_b\mathbb E e^{bZ_N(t)}+C_b.
\end{equation}
The expectation inequality \eqref{eq:ZN-exp-Foster-refined} is understood in integrated form, obtained by localization and Fatou's lemma. For $b<b_0/2$, Jensen's inequality gives
\[
e^{bZ_N(0)}
\le e^b\frac1{2N}\sum_{i=1}^N
\left(e^{2b|X_i(0)|^2}+e^{2b|\widetilde X_i(0)|^2}\right),
\]
so $\sup_N\mathbb Ee^{bZ_N(0)}<\infty$. Gr\"{o}nwall's inequality applied to \eqref{eq:ZN-exp-Foster-refined} therefore gives
\[
\sup_{N\ge1}\sup_{t\ge0}\mathbb Ee^{bZ_N(t)}<\infty.
\]
Finally choose $a>0$ such that $2a\le b$ and \eqref{eq:sec5-exp-a-choice} holds. This proves \eqref{eq:sec5-particle-exp-moment}.
\end{proof}

\begin{proof}[\textbf{Proof of Lemma \ref{lem:sec5-sampling}}]
Set
$
\sigma_{N,t}:=\frac1N\sum_{i=1}^N(\delta_{\widetilde X_i(t)}-\bar\mu_{u_i,t}).
$
The random variables $\widetilde X_i(t)$ are independent but not necessarily identically distributed, with laws $\bar\mu_{u_i,t}$. Fix $R\ge1$ and choose a Lipschitz cutoff $\chi_R$ equal to one on $B_R$, zero outside $B_{2R}$, and satisfying $\mathrm{Lip}(\chi_R)\le C/R$. For $\|\varphi\|_{BL_V}\le1$,
\[
\sigma_{N,t}(\varphi)
=\sigma_{N,t}(\chi_R\varphi)+\sigma_{N,t}((1-\chi_R)\varphi).
\]
Since $|\varphi(x)|\le1+V(x)\le C(1+|x|^2)$ and \eqref{eq:sec5-mf-gaussian} holds, there exist $c,C>0$ such that
\begin{equation}\label{eq:sampling-tail-proof}
\sup_{N\ge1}\sup_{t\ge0}\mathbb E\sup_{\|\varphi\|_{BL_V}\le1}
|\sigma_{N,t}((1-\chi_R)\varphi)|\le Ce^{-cR^2}.
\end{equation}

On $B_{2R}$, every $f=\chi_R\varphi$ satisfies
\[
\|f\|_\infty+\mathrm{Lip}(f)\le C_R,
\qquad C_R\le C(1+R^2).
\]
Partition $B_{2R}$ into cells $C_1,\ldots,C_K$ of diameter at most $h,~0<h\leq R$, with
\begin{equation}\label{eq:sampling-cell-number}
K\le C_d\left(\frac Rh\right)^d.
\end{equation}
Choose $x_k\in C_k$ and replace $f$ by the step function taking the value $f(x_k)$ on $C_k$. The resulting deterministic approximation error in $|\sigma_{N,t}(f)|$ is at most $2C_Rh$. Define
\[
\Delta_k(t):=\frac1N\sum_{i=1}^N
\left(\mathbf1_{\{\widetilde X_i(t)\in C_k\}}-\bar\mu_{u_i,t}(C_k)\right).
\]
Independence gives
\[
\mathbb E|\Delta_k(t)|^2
=\frac1{N^2}\sum_{i=1}^N\bar\mu_{u_i,t}(C_k)
\bigl(1-\bar\mu_{u_i,t}(C_k)\bigr)
\le\frac1{N^2}\sum_{i=1}^N\bar\mu_{u_i,t}(C_k),
\qquad k=1,\ldots,K.
\]
Hence, with $\bar p_k=N^{-1}\sum_{i=1}^N\bar\mu_{u_i,t}(C_k)$,
\[
\sum_{k=1}^K\mathbb E|\Delta_k(t)|
\le\frac1{\sqrt N}\sum_{k=1}^K\sqrt{\bar p_k}
\le\sqrt{\frac KN}.
\]
It follows that
\begin{equation}\label{eq:sampling-compact-refined}
\sup_{t\ge0}\mathbb E\sup_{\|\varphi\|_{BL_V}\le1}
|\sigma_{N,t}(\chi_R\varphi)|
\le 2C_Rh+C_R\sqrt{\frac KN}.
\end{equation}
For fixed $R$, choose $h_N=N^{-1/(d+2)}$. Then \eqref{eq:sampling-cell-number}--\eqref{eq:sampling-compact-refined} imply that the compact part converges to zero uniformly in $t$. Letting first $N\to\infty$ and then $R\to\infty$ in view of \eqref{eq:sampling-tail-proof} proves \eqref{eq:sec5-sampling-convergence}.

Finally, for $I_i=((i-1)/N,i/N]$ and $u_i=i/N$, $i=1,\ldots,N$, Lemma~\ref{lem:sec5-label-regularity} gives
\begin{align*}
\|\bar\mu_t^{(N)}-\bar\mu_t\|_{BL_V^*}
&\le\sum_{i=1}^N\int_{I_i}
\|\bar\mu_{u_i,t}-\bar\mu_{u,t}\|_{BL_V^*}\,du\\
&\le\sum_{i=1}^N\int_{I_i}\omega_\mu(1/N)\,du
=\omega_\mu(1/N).
\end{align*}
Taking the supremum over $t\ge0$ and using \eqref{eq:sec5-label-regularity} proves \eqref{eq:sec5-label-riemann}.

\end{proof}
\begin{proof}[\textbf{Proof of Theorem \ref{thm:sec5-uniform-chaos}}]
Under the coupling in \eqref{eq:sec5-nonlinear-particle}, the initial variable and Brownian motion for each $\widetilde X_i$ are independent of the corresponding inputs for every other index. Thus the processes are mutually independent, and $\mathscr L(\widetilde X_i(t))=\bar\mu_{u_i,t}$ for $t\ge0$. Write
\[
G(x,y):=\nabla K(x-y)+K(x-y)\nabla V(y),\qquad
H_t(x,v):=\int_{\mathbb R^d}G(x,y)\bar\mu_{v,t}(dy).
\]
By the mean value theorem, the boundedness of $D^2K$, $K$, and $\nabla K$, and Assumption~\ref{ass:basic}(iv),
\begin{equation}\label{eq:G-local-lip-proof}
|G(x,y)-G(\bar x,\bar y)|
\le L_{\mathrm{loc}}(1+|y|+|\bar y|)(|x-\bar x|+|y-\bar y|).
\end{equation}
For $i=1,\ldots,N$, write the difference between the interaction terms in the particle and nonlinear systems as
\[
\frac1N\sum_{j=1}^N A_{ij}^N G(X_i,X_j)
-\int_Q H_t(\widetilde X_i,v)\eta_{u_i}(dv)
=C_i+\xi_i+q_i,
\]
where
\begin{align*}
C_i&:=\frac1N\sum_{j=1}^N A_{ij}^N
\bigl[G(X_i,X_j)-G(\widetilde X_i,\widetilde X_j)\bigr],\\
\xi_i&:=\frac1N\sum_{j=1}^N A_{ij}^N
\bigl[G(\widetilde X_i,\widetilde X_j)-H_t(\widetilde X_i,u_j)\bigr],\\
q_i&:=\frac1N\sum_{j=1}^N A_{ij}^N H_t(\widetilde X_i,u_j)
-\int_Q H_t(\widetilde X_i,v)\eta_{u_i}(dv).
\end{align*}
Set $\Delta_i:=X_i-\widetilde X_i$ and
$R_N:=\max_{1\le i\le N}|\Delta_i|$.
 By Assumption~\ref{ass:basic}(iii),
\[
\frac{d}{dt}|\Delta_i(t)|
\le -\frac{\sigma^2m}{2}|\Delta_i(t)|
+\kappa|C_i(t)|+\kappa|\xi_i(t)|+\kappa|q_i(t)|,
\qquad i=1,\ldots,N,
\]
for almost every $t\ge0$. From \eqref{eq:G-local-lip-proof} and Lemma~\ref{lem:sec5-exp-lyapunov},
\begin{align*}
|C_i|
&\le \frac{CR_N}{N}\sum_{j=1}^N
|A_{ij}^N|(1+|X_j|+|\widetilde X_j|)\\
&\le CR_N
\left(\frac1N\sum_{j=1}^N(A_{ij}^N)^2\right)^{1/2}
\left(\frac1N\sum_{j=1}^N
(1+|X_j|+|\widetilde X_j|)^2\right)^{1/2}\\
&\le C_1R_N\sqrt{Z_N}.
\end{align*}
Here we take $C_1=\max\{1,2\sqrt{3}C_A L_{\mathrm{loc}}\}$, as justified by the Cauchy--Schwarz inequality and
\eqref{eq:row-square-constant}. It follows that
\begin{equation}\label{eq:RN-differential-proof}
\frac{d}{dt}R_N(t)
\le\left[-\frac{\sigma^2}{2}m+C_1\kappa\sqrt{Z_N(t)}\right]R_N(t)
+\kappa\bigl(\Xi_N(t)+Q_N(t)\bigr),
\end{equation}
where $\Xi_N:=\max_{1\le i\le N}|\xi_i|$ and
$Q_N:=\max_{1\le i\le N}|q_i|$.

We next estimate $\Xi_N$. Split
$\xi_i=\xi_i^{\rm off}+\xi_i^{\rm diag}$,
where the first sum is over $1\le j\le N$ with $j\ne i$.
Conditionally on $\widetilde X_i(t)$, the terms in $\xi_i^{\rm off}$ are independent and centered. Moreover, the Gaussian moment estimate implies, for every $p>2$,
\[
\sup_{1\le i,j\le N}\sup_{t\ge0}
\mathbb E\bigl|G(\widetilde X_i(t),\widetilde X_j(t))
-H_t(\widetilde X_i(t),u_j)\bigr|^p<\infty.
\]
The conditional Rosenthal inequality therefore yields
\begin{align*}
\mathbb E|\xi_i^{\rm off}(t)|^p
&\le C_p\Big[
\Big(\frac1{N^2}\sum_{\substack{1\le j\le N\\j\ne i}}
(A_{ij}^N)^2\Big)^{p/2}
+\frac1{N^p}\sum_{\substack{1\le j\le N\\j\ne i}}
|A_{ij}^N|^p
\Big].
\end{align*}
By \eqref{eq:row-square-constant},
\[
\frac1{N^2}\sum_{j=1}^N(A_{ij}^N)^2\le\frac{C_A^2}{N},
\qquad
\max_{1\le j\le N}|A_{ij}^N|\le C_A\sqrt N,
\]
and consequently
\[
\frac1{N^p}\sum_{j=1}^N|A_{ij}^N|^p
\le\frac{(C_A\sqrt N)^{p-2}}{N^p}
\sum_{j=1}^N(A_{ij}^N)^2
\le C_pN^{-p/2}.
\]
Thus $\|\xi_i^{\rm off}(t)\|_{L^p}\le C_pN^{-1/2}$.
The diagonal term satisfies
\[
\|\xi_i^{\rm diag}(t)\|_{L^p}
\le \frac{|A_{ii}^N|}{N}C_p
\le C_pN^{-1/2}.
\]
Hence
\begin{equation}\label{eq:xi-max-refined}
\|\xi_i(t)\|_{L^p}\le C_pN^{-1/2},
\qquad
\|\Xi_N(t)\|_{L^p}
\le\left(\sum_{i=1}^N\mathbb E|\xi_i(t)|^p\right)^{1/p}
\le C_pN^{-1/2+1/p}.
\end{equation}

To bound $Q_N$,  by Lemmas~\ref{lem:sec5-label-regularity} and \ref{lem:sec5-Phi-BLV}, we obtain
\[
\sup_{t\ge0}\sup_{x\in\mathbb R^d}\sup_{v\in Q}|H_t(x,v)|\le C,
\qquad
|H_t(x,v)-H_t(x,w)|
\le C\omega_\mu(|v-w|),
\quad v,w\in Q.
\]
Fix $0<\delta\le1$ and set $m_\delta:=\lceil1/\delta\rceil$ and
$h_\delta:=1/m_\delta$, so that $\delta/2\le h_\delta\le\delta$.
For each $t\ge0$ and $x\in\mathbb R^d$, let $H_{t,x}^{\delta}$ be the piecewise linear interpolation of $v\mapsto H_t(x,v)$ on the uniform partition of $Q=[0,1]$ with mesh $h_\delta$. Then
\[
\|H_t(x,\cdot)-H_{t,x}^{\delta}\|_\infty
\le C\omega_\mu(\delta),
\qquad
\|H_{t,x}^{\delta}\|_\infty\le C,
\qquad
\operatorname{Lip}(H_{t,x}^{\delta})
\le C\frac{\omega_\mu(\delta)}{\delta}.
\]
By \eqref{eq:row-square-constant} and Proposition~\ref{guanjianjiashe}, the measures $\eta_{u,N}^{A^N}$ and $\eta_u$ have uniformly bounded total mass. Thus,
\begin{align*}
|q_i(t)|
&\le C\omega_\mu(\delta)
+C\left(1+\frac{\omega_\mu(\delta)}{\delta}\right)
d_{BL}(\eta_{u_i,N}^{A^N},\eta_{u_i})\\
&\le C\left[
\omega_\mu(\delta)
+d_N\left(1+\frac{\omega_\mu(\delta)}{\delta}\right)
\right].
\end{align*}
Taking the infimum over $0<\delta\le1$ gives
\begin{equation}\label{eq:QN-graph-proof}
Q_N(t)\le C\Theta_\mu(d_N),
\qquad t\ge0.
\end{equation}

We now combine the estimates for $R_N$ and $e^{aZ_N}$. To satisfy simultaneously the moment conditions in
Lemmas~\ref{lem:sec5-lyapunov} and~\ref{lem:sec5-exp-lyapunov} and the limiting contractivity condition used in
Lemma~\ref{lem:sec5-label-regularity}, we take the common initial moment bound $M_0$ from Theorem~\ref{thm:sec5-macro-contractivity}. With
\[
D_\eta:=\|\eta\|\left(\|D^2K\|_\infty+
\|\nabla K\|_\infty\sqrt{C_VM_*}\right),
\]
we set
\[
\bar\kappa:=\min\left\{
\kappa_E,\ \frac{\sigma^2m}{4D_\eta},\
\frac{\min\{\sigma^2m/6,\omega_L\}}{2C_D C_B\|\eta\|M_*}
\right\},
\]
For $0<\kappa\le\bar\kappa$ these choices give $\gamma_*\ge\sigma^2m/4$ and $\lambda\ge\tfrac12\min\{\sigma^2m/6,\omega_L\}>0$. The constants $c_0,C_0,C_1,C_M$ above are common to this range of $\kappa$ and all $N$. Choose
\begin{equation}\label{eq:a-C0-choice-refined}
a:=\frac12\min\left\{\frac{a_0}{4},\frac{b_0}{4},\frac{\sigma^2m}{8C_0},\frac{c_0}{2C_M}\right\}.
\end{equation}
By the proof of Lemma~\ref{lem:sec5-exp-lyapunov} with $b=2a$, this choice gives \eqref{eq:sec5-particle-exp-moment}.
By \eqref{eq:ZN-drift-proof}--\eqref{eq:ZN-qv-proof}, It\^o's formula gives
\begin{equation}\label{eq:eaz-drift-refined}
d(e^{aZ_N})
\le e^{aZ_N}\left[-\frac{ac_0}{2}Z_N+aC_0\right]dt+d\mathcal N_t,
\end{equation}
where $\mathcal N_t$ is a continuous local martingale. By \eqref{eq:RN-differential-proof} and \eqref{eq:eaz-drift-refined},
\begin{align*}
d(R_Ne^{aZ_N})
\le{}&R_Ne^{aZ_N}
\left[-\frac{\sigma^2m}{2}+aC_0+C_1\kappa\sqrt{Z_N}
-\frac{ac_0}{2}Z_N\right]dt\\
&+\kappa e^{aZ_N}(\Xi_N+Q_N)dt+d\mathcal M_t,
\end{align*}
where $\mathcal M_t$ is a continuous local martingale.
Young's inequality gives
\[
C_1\kappa\sqrt z
\le\frac{ac_0}{4}z+\frac{C_1^2\kappa^2}{ac_0}.
\]
In particular, the following sufficient threshold ensures $C_1^2\kappa_*^2/(ac_0)\le\sigma^2m/8$,
\begin{equation}\label{eq:kappa-coupling-choice-refined}
\kappa_*:=\min\left\{\bar\kappa,\frac{\sigma}{C_1}\sqrt{\frac{a c_0m}{8}}\right\}.
\end{equation}
Then, for $0<\kappa<\kappa_*$ and $z\ge1$,
\[
-\frac{\sigma^2m}{2}+aC_0+C_1\kappa\sqrt z-\frac{ac_0}{2}z
\le-\frac{\sigma^2m}{4}.
\]
After localization, applying the integrating factor $e^{\sigma^2mt/4}$ and using Fatou's lemma gives
\[
\mathbb E[R_N(t)e^{aZ_N(t)}]
\le\kappa\int_0^t e^{-\sigma^2m(t-s)/4}
\mathbb E\!\left[e^{aZ_N(s)}(\Xi_N(s)+Q_N(s))\right]ds,
\]
where $R_N(0)=0$. Let $q=p/(p-1)<2$. By H\"older's inequality, \eqref{eq:sec5-particle-exp-moment}, and \eqref{eq:xi-max-refined},
\[
\mathbb E[e^{aZ_N}\Xi_N]
\le \|e^{aZ_N}\|_{L^q}\|\Xi_N\|_{L^p}
\le C_pN^{-1/2+1/p}.
\]
Also, \eqref{eq:QN-graph-proof} and the exponential moment give
\[
\mathbb E[e^{aZ_N}Q_N]
\le C\Theta_\mu(d_N).
\]
Thus,
\begin{equation}\label{eq:weighted-RN-final-proof}
\sup_{t\ge0}\mathbb E[R_N(t)e^{aZ_N(t)}]
\le C_pN^{-1/2+1/p}+C\Theta_\mu(d_N).
\end{equation}
For $\|\varphi\|_{BL_V}\le1$,
\[
|\varphi(X_i)-\varphi(\widetilde X_i)|
\le |\Delta_i|(1+V(X_i)+V(\widetilde X_i)),
\qquad i=1,\ldots,N.
\]
Since $V(x)\le C(1+|x|^2)$,
\[
\|\bar\mu_t^N-\widetilde\mu_t^N\|_{BL_V^*}
\le CR_N(t)Z_N(t).
\]
For fixed $a>0$, $z\le C_ae^{az}$ on $[1,\infty)$, so
\[
\|\bar\mu_t^N-\widetilde\mu_t^N\|_{BL_V^*}
\le C_aR_N(t)e^{aZ_N(t)}.
\]
Combining this with \eqref{eq:weighted-RN-final-proof},
\[
\sup_{t\ge0}\mathbb E\|\bar\mu_t^N-\widetilde\mu_t^N\|_{BL_V^*}
\le C_pN^{-1/2+1/p}+C\Theta_\mu(d_N).
\]
Finally,
\[
\widetilde\mu_t^N-\bar\mu_t
=\left(\widetilde\mu_t^N-\bar\mu_t^{(N)}\right)
+\left(\bar\mu_t^{(N)}-\bar\mu_t\right).
\]
By Lemma~\ref{lem:sec5-sampling} and the triangle inequality, we obtain \eqref{eq:sec5-uniform-chaos}. The convergence follows from Proposition~\ref{guanjianjiashe}, \eqref{eq:sec5-label-regularity}, \eqref{eq:graph-error-modulus}, and \eqref{eq:sec5-sampling-convergence}.
\end{proof}
\begin{proof}[\textbf{Proof of Corollary \ref{thm:sec5-practical-stability}}]
By the triangle inequality,
\[
\|\bar\mu_t^N-\mu_\infty\|_{BL_V^*}
\le\|\bar\mu_t^N-\bar\mu_t\|_{BL_V^*}
+\|\bar\mu_t-\mu_\infty\|_{BL_V^*}.
\]
The first term is bounded by Theorem~\ref{thm:sec5-uniform-chaos}. For the second,
\[
\|\bar\mu_t-\mu_\infty\|_{BL_V^*}
\le\int_Q\|\bar\mu_{u,t}-\mu_\infty\|_{BL_V^*}\,du
\le Ce^{-\lambda t}\sup_u\|\bar\mu_{u,0}-\mu_\infty\|_{BL_V^*}
\]
by Theorem~\ref{thm:sec5-macro-contractivity}. Taking expectations and then the upper limit as $t\to\infty$ proves the fixed-$N$ bound. The four error terms on its right-hand side converge to zero as $N\to\infty$, by Theorem~\ref{thm:sec5-uniform-chaos} and the convergence estimates used in its proof. This yields \eqref{eq:sec5-practical-limsup}.
\end{proof}
\vspace{0.5cm}
{\bf Conflicts of interest.} The authors declare no conflicts of interest.\\


\end{document}